\documentclass[11pt,reqno]{amsart}
\usepackage{amsmath,amssymb}
\usepackage[letterpaper,textwidth=6.48in]{geometry}
\usepackage[hidelinks]{hyperref}
\allowdisplaybreaks[1]
\hypersetup{pdftitle={New multivariate extensions of Ramanujan's 1psi1 summation},
  pdfauthor={Michael J. Schlosser}}

\numberwithin{equation}{section}
\newtheorem{theorem}{Theorem}[section]

\newtheorem{lemma}[theorem]{Lemma}
\newtheorem{corollary}[theorem]{Corollary}
\newtheorem{openproblem}[theorem]{Open problem}
\theoremstyle{remark}
\newtheorem{remark}[theorem]{Remark}

\newcommand{\Z}{\mathbb Z}
\newcommand{\C}{\mathbb C}
\newcommand{\bk}{\mathbf{k}}
\newcommand{\bK}{\mathbf{K}}
\newcommand{\bu}{\mathbf{u}}
\newcommand{\bv}{\mathbf{v}}
\newcommand{\bt}{\mathbf{t}}
\newcommand{\one}{\mathbf{1}}
\newcommand{\sgn}{\operatorname{sgn}}
\newcommand{\bJ}{\mathbf J}
\newcommand{\bL}{\mathbf L}
\newcommand{\bw}{\mathbf w}
\newcommand{\shift}{\mathcal T}

\title[New multivariate Ramanujan summations]{New multivariate extensions\\
  of Ramanujan's \texorpdfstring{\({}_1\psi_1\)}{1psi1} summation}
\author[M. J. Schlosser]{Michael J. Schlosser}
\address{Faculty of Mathematics, University of Vienna,
  Oskar-Morgenstern-Platz 1, 1090 Vienna, Austria}
\email{michael.schlosser@univie.ac.at}

\begin{document}

\begin{abstract}
We derive multivariate extensions of Ramanujan's \({}_1\psi_1\) summation
whose summands contain a Macdonald-type determinant with independent
row parameters.
Two new multivariate \(q\)-Pfaff--Saalsch\"utz summations follow by
specializing a multivariate Jackson summation previously established by
the author. Cauchy's method of bilateralization then yields the
multivariate \({}_1\psi_1\) summations.

With equal row parameters, our summations recover a special case of
Aomoto's multivariate \({}_1\psi_1\) summation and a multivariate
\({}_1\psi_1\) summation of Warnaar. We give a new proof of Aomoto's full
summation by bilateralizing Rains's skew \(q\)-Pfaff--Saalsch\"utz
summation and determine its sharp generic domain of absolute convergence.
We also evaluate a two-block bilateral sum as a finite combination of
products of Aomoto's evaluations and Kaneko's Macdonald polynomial moments.

The multivariate \({}_1\psi_1\) summations yield two extensions of Jacobi's
triple product identity, including a new deformation of the \(A_m^{(1)}\)
affine denominator identity. Further, we apply the determinant method to
deduce new ordinary bilateral summations of types \(C\) and \(D\) from
Dougall's \({}_2H_2\) summation.
\end{abstract}

\maketitle

\section{Introduction}

Ramanujan's \({}_1\psi_1\) summation, in its usual bilateral form, is
\begin{equation}
 \sum_{k\in\Z}\frac{(a)_k}{(b)_k}z^k
   =\frac{(q,b/a,az,q/az)_\infty}{(b,q/a,z,b/az)_\infty},
 \qquad |b/a|<|z|<1 .
 \label{eq:ramanujan}
\end{equation}
Here \(q\) is the base and \((a)_k=(a;q)_k\) is a \(q\)-shifted
factorial. In slash notation, a juxtaposed product following the slash
is read as the denominator, so \(b/az\) means \(b/(az)\).
Hardy described this summation as
\textquotedblleft a remarkable formula with many parameters\textquotedblright\
\cite[Sec.~12.12]{Hardy}. It contains the nonterminating \(q\)-binomial
theorem and Jacobi's triple product identity as special cases.
We refer to \cite{GR,Warnaar} for background and references.

Multivariate extensions of Ramanujan's \({}_1\psi_1\) summation were
obtained by Milne \cite{MilneU}, Gustafson \cite[Theorem~1.17]{Gustafson},
and Milne and Schlosser \cite[Theorem~3.2]{MilneSchlosser} in type \(A\).
Ito and Forrester \cite{DixonAnderson} gave a \(q\)-difference-equation
treatment of the Milne and Gustafson summations. Gustafson and
Krattenthaler \cite[Theorem~5, (1.11)]{GK} obtained another type \(A\)
evaluation by expanding a Vandermonde determinant. The present author
\cite[Theorem~2.1]{SchlosserDet} and Rosengren and Schlosser
\cite[Sec.~6]{RSbilateral} used determinant evaluations to derive
further multivariate \({}_1\psi_1\) summations.
Other precedents include Aomoto's bilateral \(A\)-type Jackson integral,
in the form given by Ito and Forrester
\cite[Proposition~3.6, (3.12)--(3.13)]{ItoForrester}, and Warnaar's
multiple \({}_1\psi_1\) summation \cite[p.~21, unnumbered display following
the specialization of (6) to \(A_{n-1}\)]{Warnaar}, derived from
Macdonald's affine-root-system identity \cite{FormalAffine}. Milne \cite{MilneSchur} gave bilateral summations
of Schur function argument, which Kaneko \cite{Kaneko} extended to
Macdonald polynomial argument. Kaneko also obtained a multivariate
triple product as a limit. Baker and Forrester
\cite[Theorem~6.1]{BakerForrester} rederived Kaneko's summation using the
multivariate \(q\)-Gauss summation, following Andrews's proof in the
one-variable case. Warnaar extended Kaneko's summation to two alphabets
\cite[Theorem~2.6]{WarnaarSelberg}.

Our new multivariate \({}_1\psi_1\) summations have a determinant factor
with independent row parameters \(t_1,\ldots,t_m\).
Write \(y_i=u_iq^{k_i}\), let
\(\Delta(\mathbf y)=\det[y_i^{m-j}]_{i,j=1}^m\), and let \(T_{s,y_i}\)
replace \(y_i\) by \(sy_i\). Then
\begin{equation}
 \left(\prod_{i=1}^{m}(1-t_iT_{t_i,y_i})\right)\Delta(\mathbf y)
 =\det_{1\le i,j\le m}\bigl[y_i^{m-j}(1-t_i^{m+1-j})\bigr].
 \label{eq:detintro}
\end{equation}
We call the determinant in \eqref{eq:detintro} a \emph{Macdonald-type
determinant}.
Each factor acts on a single row, since
\(T_{t_i,y_i}y_i^{m-j}=t_i^{m-j}y_i^{m-j}\).
Macdonald's generating difference operator
\cite[Chapter~VI, Section~3, (3.2) and (3.4\(_r\))]{MacdonaldBook}
uses shifts of the Vandermonde to form the coefficients of its
\(q\)-shift terms. For a subset \(I\subseteq\{1,\ldots,m\}\),
the coefficient of \(z^{|I|}\prod_{i\in I}T_{q,y_i}\) is
\((\prod_{i\in I}T_{t,y_i})\Delta(\mathbf y)/\Delta(\mathbf y)\),
the ratio of the Vandermonde with \(y_i\) replaced by \(ty_i\)
for \(i\in I\) to the original Vandermonde.
Expanding the product of operators in \eqref{eq:detintro} uses
the same subset expansion of shifts on \(\Delta(\mathbf y)\),
with shift parameter \(t_i\) and weight \(-t_i\) in row \(i\).
The weight for a subset \(I\) is thus \(\prod_{i\in I}(-t_i)\).

We use \emph{Macdonald-type \({}_1\psi_1\) series} for the bilateral
series with the determinant factor \eqref{eq:detintro}. Their indices
range independently over \(\Z\). In Kaneko's \({}_1\Psi_1\) series
\cite{Kaneko}, the summand involves a Macdonald polynomial and the
indices form a weakly decreasing integer signature.
In the bilateral summations of Rosengren and Schlosser
\cite[Sec.~6]{RSbilateral}, the Vandermonde factor in
\(q^{k_1},\ldots,q^{k_r}\) forces the summand to vanish whenever two
indices coincide. In the present sums, even the term with all indices
zero is generically nonzero.

For example, with two rows, the determinant \eqref{eq:detintro} is
\((1-t_1)(1-t_2)((1+t_1)y_1-(1+t_2)y_2)\).
If all the row parameters are equal to \(t\), a factor
\(1-t^{m+1-j}\) can be taken out of each column \(j\). The remaining
determinant is a Vandermonde.

Our starting point is the multivariate terminating \({}_8\phi_7\)
summation in \cite[Theorem~4.1]{MacdonaldJackson}, obtained using a
matrix inverse \cite[Corollary~A.4]{MacdonaldJackson} associated with the
Pieri formula for Macdonald polynomials. Two specializations lead to finite summations of
\(q\)-Pfaff--Saalsch\"utz type. We use Cauchy's method, which consists
of shifting the summation indices before allowing the cutoffs to
tend to infinity. The one-variable passage from the \(q\)-Pfaff--Saalsch\"utz summation
to Ramanujan's summation by this method was given in
\cite[Sec.~3]{AbelRothe}. In the present setting the same shift of all
the indices preserves the pair differences. The determinant
\eqref{eq:detintro} appears in the limit, and the two terminating
\(q\)-Pfaff--Saalsch\"utz summations yield the two new multivariate
\({}_1\psi_1\) summations proved in Section~\ref{sec:bilateral}.

Theorems~\ref{thm:finitefirst} and~\ref{thm:finitesecond} give the two
multivariate \(q\)-Pfaff--Saalsch\"utz summations. Their bilateral limits,
Theorems~\ref{thm:first} and~\ref{thm:second}, extend Ramanujan's
\({}_1\psi_1\) summation with individual-index factors and with a
constrained total-degree argument, respectively. Corollary~\ref{cor:total}
gives the total-degree summation with an independent argument.
In Section~\ref{sec:total} we evaluate the sum over all integer tuples
with prescribed total \(k_1+\cdots+k_m=N\). This evaluation allows us
to lift any absolutely summable bilateral sequence to a multilateral
sum with the determinant \eqref{eq:detintro}.
Milne \cite[Lemma~7.3]{MilneBalanced} gave a terminating summation
lemma of this kind, and Bhatnagar and Schlosser
\cite[Theorem~11.1]{BhatnagarSchlosserSIGMA} gave an elliptic extension.
Multilateral extensions were given by Milne and Schlosser
\cite[Lemmas~4.3 and~4.9]{MilneSchlosser}, and related multilateral
lemmas were given by Spiridonov and Warnaar
\cite[Lemmas~7.1 and~7.2]{SpiridonovWarnaar}.
Rosengren \cite[Theorem~3.1 and Corollary~4.4]{RosengrenGR}
uses the same grouping by total in a terminating elliptic setting.

Section~\ref{sec:equal} treats specializations of the determinantal
row parameters.
When the determinantal row parameters are equal, the summation with
shifted factorials indexed by the individual \(k_i\) gives a special case
of Aomoto's bilateral \(A\)-type Jackson integral, as presented by
Ito and Forrester \cite{ItoForrester}. The summation with shifted
factorials indexed by the total degree and an independent argument
recovers Warnaar's multivariate \({}_1\psi_1\) summation \cite{Warnaar}.

In Section~\ref{sec:aomoto-full} we derive Aomoto's full summation by
Cauchy's method, starting from Rains's skew \(q\)-Pfaff--Saalsch\"utz
summation \cite[Corollary~4.9]{RainsSkew}. We first express the finite
identity on a box with unrestricted starting nodes, using the
Noumi--Sano operators \cite{NoumiSano}. A coefficient limit then gives the
bilateral evaluation with \(B/a\) independent of \(xt\). We also determine
the sharp domain of absolute convergence for generic parameters.

In Section~\ref{sec:two-block}, Theorem~\ref{thm:two-block} extends the determinant method
of \cite{SchlosserDet} from moments of individual rows to moments of
coupled blocks of rows. The condition \(qts=1\) cancels the
shifted-factorial quotients coupling the two blocks. An independent
variable marking the total degree gives a nonempty domain of absolute
convergence and allows us to evaluate the resulting sum using Aomoto's
products and Kaneko's Macdonald polynomial moments.
For the summation with shifted factorials indexed by the individual
indices, a general evaluation with independent determinantal row
parameters and an independent total-degree argument remains open.

Section~\ref{sec:triples} gives two extensions of Jacobi's triple product
identity, one with a quadratic weight in every index and one with such
a weight in the total degree. As the row parameters tend to zero, the
first formula yields the affine denominator identity of type \(A_m^{(1)}\).
At the same limit, the slice of total degree zero in the second formula
yields the identity of type \(A_{m-1}^{(1)}\).
Finally, in Section~\ref{sec:dougall} we evaluate the one-variable sums
in the determinant using Dougall's \({}_2H_2\) summation and deduce
multilateral summations of types \(C\) and \(D\).

The author presented the
principal multivariate \({}_1\psi_1\) summations in a contributed talk
at the Joint Mathematics Meetings, AMS Special Session
on \textquotedblleft Special Functions and \(q\)-Series\textquotedblright,
in Seattle in January 2016 \cite{Talk}.

\section{Two multivariate \texorpdfstring{\(q\)}{q}-Pfaff--Saalsch\"utz summations}\label{sec:finite}

Throughout, \(0<|q|<1\). For \(a\in\C\) and \(h\ge0\) we use
\[
 (a)_\infty=(a;q)_\infty=\prod_{j=0}^\infty(1-aq^j),
 \qquad
 (a)_h=(a;q)_h=\prod_{j=0}^{h-1}(1-aq^j),
 \qquad
 (a)_{-h}=(a;q)_{-h}=\frac{1}{(aq^{-h})_h}.
\]
Equivalently, \((a)_k=(a)_\infty/(aq^k)_\infty\) for \(k\in\Z\)
where the quotient is defined.
For a list of parameters we write
\((a_1,\ldots,a_s)_k=\prod_{\nu=1}^s(a_\nu)_k\).
We shall use the splitting and reversal identities
\begin{equation}
 (a)_{h+k}=(a)_h(aq^h)_k,\qquad
 (a)_k=(-a)^k q^{\binom{k}{2}}(q^{1-k}/a)_k ,
 \label{eq:splitreverse}
\end{equation}
for integer indices wherever both sides are defined. Unless otherwise
indicated, parameters are taken to be generic subject to the stated
restrictions. Specializations at removable singularities are understood
after cancellation.

Let \(m\ge1\), put \(T=t_1\cdots t_m\), and write
\(|\bk|=k_1+\cdots+k_m\), also for integer vectors with negative entries.
For a vector \(\bv=(v_1,\ldots,v_m)\) let
\(\Delta(\bv)=\prod_{i<j}(v_i-v_j)\). For \(h\ge0\) define the ratios
\[
 r_i(h;\alpha)=
 \frac{(\alpha t_i v_i q)_h}{(\alpha v_i q)_h}
 \prod_{s=1}^m\frac{(qt_i v_i/v_s)_h}{(qv_i/v_s)_h},
 \qquad r_i(-1;\alpha)=0 .
\]
For \(\bK\in\Z_{\ge0}^m\) set
\begin{align}
 \mathcal H_\alpha(\bK;\bv)
 &=
 \frac{1}{\Delta(\bv)}
 \det_{1\le i,j\le m}\!
 \left[(v_iq^{K_i})^{m-j}
  \bigl(r_i(K_i;\alpha)-t_i^{m+1-j}r_i(K_i-1;\alpha)\bigr)\right]
 \notag\\
 &\quad{}\times
 \prod_{i<j}q^{-K_j}t_j^{K_i-K_j}
    \frac{(v_i/t_jv_j)_{K_i-K_j}}
         {(qt_i v_i/v_j)_{K_i-K_j}} .
 \label{eq:H}
\end{align}
We suppress the dependence of \(\mathcal H_\alpha\) on \(\bt=(t_1,\ldots,t_m)\) and set
\(\mathcal H=\mathcal H_0\). Factoring \(r_i(K_i;\alpha)\)
from row \(i\) gives the determinant in \cite[Theorem~4.1]{MacdonaldJackson},
with its row parameters replaced by \(1/t_i\). Indeed, for \(K_i>0\),
\[
 \frac{r_i(K_i-1;\alpha)}{r_i(K_i;\alpha)}
 =\frac{1-\alpha v_i q^{K_i}}{1-\alpha t_i v_i q^{K_i}}
   \prod_{s=1}^m\frac{v_iq^{K_i}-v_s}{t_i v_iq^{K_i}-v_s}.
\]
At \(K_i=0\) the numerator with \(s=i\) vanishes, in agreement with
the convention in \eqref{eq:H}. The product normalization gives
\(\mathcal H_\alpha(\mathbf 0;\bv)=1\).

Write \(L=|\bK|\), \(\delta_i=L-K_i\), and let \(J\ge0\) be an
integer. In the notation \eqref{eq:H}, the multivariate Jackson summation of
\cite[Theorem~4.1]{MacdonaldJackson} reads
\begin{align}
 &\sum_{\substack{\bK\in\Z_{\ge0}^m\\ L\le J}}
 \mathcal H_\alpha(\bK;\bv)\,
 \frac{(d,q^{-J})_L q^L}{(bdq^{-J}/\alpha,\alpha Tq/b)_L}
 \prod_{i=1}^{m}\frac{(bv_i,\alpha^2 T v_iq^{1+J}/bd)_{K_i}}
                     {(\alpha t_i v_iq/d,\alpha t_i v_iq^{1+J})_{K_i}}
 \frac{(dq^{-J}/\alpha v_i)_{\delta_i}}
      {t_i^{\delta_i}(dq^{-J}/\alpha t_i v_i)_{\delta_i}}
 \notag\\
 &=\frac{(\alpha q/b,\alpha Tq/bd)_J}
         {(\alpha q/bd,\alpha Tq/b)_J}
    \prod_{i=1}^m
     \frac{(\alpha t_i v_iq,\alpha v_iq/d)_J}
          {(\alpha v_iq,\alpha t_i v_iq/d)_J}.
 \label{eq:jackson}
\end{align}
For \(m=1\), write \(v=v_1\) and \(t=t_1\). Then \(\delta_1=0\),
and \eqref{eq:jackson} reduces to Jackson's terminating balanced
very-well-poised \({}_8\phi_7\) summation \cite[Eq.~(II.22)]{GR}.
In the notation \({}_8W_7(A;B,C,D,E,q^{-J};q,q)\), take
\[
 (A,B,C,D,E)=(\alpha tv,bv,d,t,\alpha^2tvq^{1+J}/bd).
\]
The balancing condition is \(BCDE=A^2q^{J+1}\).
We have absorbed part of the powers of \(t_i\) into the pair factors
in \eqref{eq:H}. The remaining factor \(\prod_i t_i^{-\delta_i}\)
is included in the complementary quotients in \eqref{eq:jackson}.

\begin{theorem}[A multivariate \(q\)-Pfaff--Saalsch\"utz summation with shifted factorials indexed by the individual indices]\label{thm:finitefirst}
Let \(w,x\) be nonzero parameters. Put \(A_i=w v_i\) and
\(B_i=t_i A_i\). Then
\begin{equation}
 \sum_{\substack{\bK\in\Z_{\ge0}^m\\ L\le J}}
    \mathcal H(\bK;\bv)\,
    \frac{(q)_J x^L}{(q)_{J-L}(xq^{J-L})_L}
    \prod_{i=1}^m
       \frac{(A_i/x)_{K_i}}{(B_i)_{K_i}}\,
       \frac{(A_i q^{J-\delta_i})_{\delta_i}}
            {(B_i q^{J-\delta_i})_{\delta_i}}
    =\frac{(xT)_J}{(x)_J}\prod_{i=1}^m\frac{(A_i)_J}{(B_i)_J},
 \label{eq:finitefirst}
\end{equation}
\end{theorem}

\begin{proof}
For \eqref{eq:finitefirst}, set \(d=\alpha q/w\) and \(b=w/x\) in
\eqref{eq:jackson}, and let \(\alpha\to0\) at fixed \(J\).
The remaining total-degree factor and complementary quotient are
\[
 \frac{(q^{-J})_L q^L}{(q^{1-J}/x)_L}
 =\frac{(q)_J x^L}{(q)_{J-L}(xq^{J-L})_L},
 \qquad
 \frac{(q^{1-J}/A_i)_{\delta_i}}
      {t_i^{\delta_i}(q^{1-J}/B_i)_{\delta_i}}
 =\frac{(A_i q^{J-\delta_i})_{\delta_i}}
            {(B_i q^{J-\delta_i})_{\delta_i}},
\]
by \eqref{eq:splitreverse}. The surviving row quotient is
\((A_i/x)_{K_i}/(B_i)_{K_i}\), and the right-hand side has the
displayed limit.
\end{proof}

For \(m=1\), \(\mathcal H(K_1;v_1)=(t_1)_{K_1}/(q)_{K_1}\)
and \(\delta_1=0\). Using the first identity in the display in the proof
to rewrite the factor depending on \(L=K_1\), we obtain the
\(q\)-Pfaff--Saalsch\"utz summation with upper parameters
\(A_1/x,t_1,q^{-J}\) and lower parameters \(B_1,q^{1-J}/x\).

\begin{theorem}[A multivariate \(q\)-Pfaff--Saalsch\"utz summation with shifted factorials indexed by the total degree]\label{thm:finitesecond}
Let \(c,d\) be nonzero parameters. Then
\begin{equation}
 \sum_{\substack{\bK\in\Z_{\ge0}^m\\ L\le J}}
    \mathcal H(\bK;\bv)\,
    \frac{(d,q^{-J})_L q^L}{(cT,dq^{1-J}/c)_L}
   =\frac{(c,cT/d)_J}{(cT,c/d)_J}.
 \label{eq:finitesecond}
\end{equation}
\end{theorem}

\begin{proof}
For \eqref{eq:finitesecond}, set \(b=\alpha q/c\) in
\eqref{eq:jackson} and let \(\alpha\to0\) with \(d\) fixed. All
arguments in the \(K_i\)-factorials outside the determinant tend to
zero. In every complementary quotient the two arguments grow
inversely with \(\alpha\) and their ratio is \(t_i\). Consequently
the quotient including \(t_i^{-\delta_i}\) tends to one.
The only surviving factors outside \(\mathcal H\) are those
depending on \(L\). The product side tends to the right-hand side
of \eqref{eq:finitesecond}.
\end{proof}

For \(m=1\), \(T=t_1\), \(L=K_1\), and
\(\mathcal H(K_1;v_1)=(t_1)_{K_1}/(q)_{K_1}\).
Thus \eqref{eq:finitesecond} is the \(q\)-Pfaff--Saalsch\"utz summation
with upper parameters \(d,t_1,q^{-J}\) and lower parameters
\(ct_1,dq^{1-J}/c\).

\section{Bilateralization}\label{sec:bilateral}

For \(\bu=(u_1,\ldots,u_m)\) and \(\bk\in\Z^m\) put \(S=|\bk|\)
and \(d_{ij}=k_i-k_j\). Define
\begin{align}
 \mathcal K(\bk;\bu,\bt)
 &=
 \frac{1}{\Delta(\bu)}
  \det_{1\le i,j\le m}\bigl[(u_i q^{k_i})^{m-j}
                          (1-t_i^{m+1-j})\bigr]
 \prod_{i<j}q^{-k_j}t_j^{d_{ij}}
       \frac{(u_i/t_j u_j)_{d_{ij}}}
            {(qt_i u_i/u_j)_{d_{ij}}}, \label{eq:kernel}\\
 \Omega=\Omega(\bu,\bt;q)&=\prod_{i,s=1}^m\frac{(qt_i u_i/u_s)_\infty}{(qu_i/u_s)_\infty}.
 \notag
\end{align}
The kernel \(\mathcal K\) is invariant under \(\bk\mapsto\bk+h\one\) for any
integer \(h\), where \(\one=(1,\ldots,1)\in\Z^m\). The powers of \(q^h\) from scaling the determinant
cancel those in the product of \(q^{-k_j}\).

In the finite identities make the substitutions
\begin{equation}
  K_i=n+k_i,\qquad v_i=u_iq^{-n},\qquad J=mn+N .
  \label{eq:center}
\end{equation}
For fixed \(\bk\), the ratios in \(r_i(n+k_i;0)\) and
\(r_i(n+k_i-1;0)\) tend to the \(i\)-th group of factors of \(\Omega\).
Under \eqref{eq:center}, both \(\prod_{i<j}q^{-K_j}\) and
\(\Delta(\bv)\) acquire the factor \(q^{-n\binom m2}\), which cancels
in \eqref{eq:H}. The differences \(K_i-K_j=k_i-k_j\) are unchanged.
Hence the pointwise limit is
\begin{equation}
 \lim_{n\to\infty}\mathcal H(n\one+\bk;\bu q^{-n})
    =\Omega\,\mathcal K(\bk;\bu,\bt).
 \label{eq:centerlimit}
\end{equation}

The following estimate will be used in both bilateralizations.
For \(s\in\mathbb R\) write \(s_+=\max(s,0)\), and let
\[
 P(\bk)=\prod_{i<j}
   |t_j|^{(k_i-k_j)_+}|t_i|^{(k_j-k_i)_+}.
\]
For fixed \(\bu,\bt\), the finite kernel satisfies
\[
 \bigl|\mathcal H(n\one+\bk;\bu q^{-n})\bigr|\le C P(\bk),
\]
where \(C\) is independent of \(n\) and \(\bk\) on the finite
summation domain \(k_i\ge-n\) for all \(i\). By \eqref{eq:centerlimit},
the same bound holds for \(\Omega\mathcal K(\bk;\bu,\bt)\).
To prove the finite bound, the ratios \(r_i(h;0)\) are bounded uniformly for \(h\ge0\).
Each determinant term with variables of moduli \(y_i=|u_iq^{k_i}|\)
is bounded, up to a constant from its row coefficients, by
\(\prod_{i<j}\max(y_i,y_j)\). This follows by assigning the
exponents \(m-1,\ldots,0\) in decreasing order to the \(y_i\)'s.
Multiplying the determinant bound by \(\prod_{i<j}|q|^{-k_j}\)
gives a bound proportional to \(\prod_{i<j}\max(1,|q|^{d_{ij}})\).
For \(d_{ij}\ge0\) the pair quotient in \eqref{eq:kernel},
including \(t_j^{d_{ij}}\), is bounded by a constant times
\(|t_j|^{d_{ij}}\). For \(d_{ij}=-h<0\), write \(U=u_i/u_j\) and use
\begin{equation}
 t_j^{-h}\frac{(U/t_j)_{-h}}{(qt_iU)_{-h}}
      = q^h t_i^h \frac{(1/t_iU)_h}{(qt_j/U)_h}.
 \label{eq:pairreverse}
\end{equation}
This removes the factor \(|q|^{-h}\) from the determinant bound
and proves the estimate.

In particular, if \(|t_i|<1\) for every \(i\), then
\begin{equation}
  \sup_{s\in\Z}\sum_{\substack{\bk\in\Z^m\\|\bk|=s}} P(\bk)<\infty .
  \label{eq:uniformslice}
\end{equation}
Indeed, common translations reduce \(s\) to one of \(m\) residues.
The triangle inequality gives
\[
 \sum_i|k_i-s/m|\le(2/m)\sum_{i<j}|k_i-k_j|.
\]
Hence the bound
\(P(\bk)\le(\max_i |t_i|)^{\sum_{i<j}|k_i-k_j|}\)
is summable on each of the finitely many representative slices.

\subsection{The summation with individual row factorials}

\begin{theorem}[A multivariate extension of Ramanujan's \({}_1\psi_1\) summation with individual-index factors]\label{thm:first}
Suppose \(0<|x|<1\) and \(0<|t_i|<1\) for \(1\le i\le m\). Then
\begin{align}
 \sum_{\bk\in\Z^m}\mathcal K(\bk;\bu,\bt)\,
        x^{|\bk|}\prod_{i=1}^m\frac{(a u_i)_{k_i}}{(x a t_i u_i)_{k_i}}
 &=
 \frac{(xT)_\infty}{(x)_\infty \Omega}
 \prod_{i=1}^m\frac{(x a u_i,q/x a u_i)_\infty}
                    {(x a t_i u_i,q/a u_i)_\infty}.
 \label{eq:first}
\end{align}
\end{theorem}

\begin{proof}
In \eqref{eq:finitefirst} use \eqref{eq:center} and set \(w=xa\).
In both bilateralizations below we may take \(N=n\to\infty\).
After the substitution the finite row arguments are
\(A_iq^{-n}\) and \(B_iq^{-n}\), where now \(A_i=x a u_i\) and
\(B_i=t_i A_i\). Distribute \(x^L\) among the rows and divide by
\[
 \prod_{i=1}^m
   \frac{x^n(a u_iq^{-n})_n}{(B_iq^{-n})_n}
 =\prod_{i=1}^m t_i^{-n}\frac{(q/a u_i)_n}{(q/B_i)_n}.
\]
After this normalization, the factor in row \(i\) is
\(x^{k_i}(a u_i)_{k_i}/(B_i)_{k_i}\). The complementary quotient
in row \(i\) becomes
\[
 \frac{(A_i q^{N-S+k_i})_{\delta_i}}
      {(B_i q^{N-S+k_i})_{\delta_i}}.
\]
For fixed \(\bk\), the complementary quotient tends to one as
\(N\to\infty\). The three shifted factorials in the quotient
\((q)_J/[(q)_{J-L}(xq^{J-L})_L]\) tend to
\((q)_\infty\), \((q)_\infty\) and \(1\), respectively.
The normalized product side is
\[
 \frac{(xT)_J}{(x)_J}
 \prod_{i=1}^m \frac{(q/A_i)_n(A_i)_{J-n}}
                       {(q/a u_i)_n(B_i)_{J-n}}.
\]
Together with \eqref{eq:centerlimit} this gives all the factors on
the right of \eqref{eq:first}.

To justify the limit under the sum, for \(k_i\ge0\) the factor
\(x^{k_i}(a u_i)_{k_i}/(B_i)_{k_i}\) is bounded in modulus by a
constant times \(|x|^{k_i}\). For \(k_i=-h<0\), it equals
\(t_i^h(q/B_i)_h/(q/a u_i)_h\) and is therefore bounded in modulus
by a constant times \(|t_i|^h\). The quotient
\((q)_J/[(q)_{J-L}(xq^{J-L})_L]\) is bounded independently of
\(J\) and \(L\) for \(0\le L\le J\) and fixed \(|x|<1\). Reversing the negative powers of \(q\) in a complementary
quotient bounds it by a constant times \(|t_i|^{-(S-k_i-N)_+}\).
This costs at most \(|t_i|^{-(-k_i)_+}\), since \(S\le N\).
If \(S-k_i-N>0\), then \(k_i<0\) and there is a positive index
\(k_j\), \(j\ne i\). The pair \(i,j\) in \(P(\bk)\) contains
\(|t_i|^{k_j-k_i}\), which absorbs the cost. The pairs chosen
for distinct negative indices are distinct. After these cancellations
the complete summand is bounded by a constant times
\(\prod_i |x|^{(k_i)_+}|t_i|^{(-k_i)_+}\).
This is summable over \(\Z^m\). Extending the centered summands
by zero outside their finite summation domains, we may pass to the
limit by Tannery's theorem.
\end{proof}

For \(m=1\), the kernel \(\mathcal K\) is \(1-t_1\). Dividing by this factor
and taking \(a u_1=A,\ t_1=B/Ax,\ x=z\) yields
\eqref{eq:ramanujan} with parameters \(A,B,z\).

\subsection{A summation depending on the total degree}

The second specialization gives a multivariate extension of
Ramanujan's \({}_1\psi_1\) summation with shifted factorials indexed
by the total degree.

\begin{theorem}[A multivariate \({}_1\psi_1\) summation with a constrained argument]\label{thm:second}
Let \(z=b/aT\) and suppose \(0<|z|<1\) and \(0<|t_i|<1\) for
\(1\le i\le m\). Then
\begin{equation}
 \sum_{\bk\in\Z^m}\mathcal K(\bk;\bu,\bt)\,
       \frac{(a)_{|\bk|}}{(b)_{|\bk|}}
       \left(\frac{b}{aT}\right)^{|\bk|}
 =
 \frac{(qT/b,b/T,b/a)_\infty}{(b/aT,b,q/a)_\infty \Omega}.
 \label{eq:second}
\end{equation}
\end{theorem}

\begin{proof}
Write \(U=mn\) and take \(J=U+N\) in \eqref{eq:center}.
In \eqref{eq:finitesecond} set
\[
 d=a q^{-U},\qquad c=(b/T)q^{-U}.
\]
Divide by the total-degree factor at \(L=U\). At \(L=U+S\), the
ratio is, by splitting and reversing factorials,
\[
 \frac{(a,q^{-N})_S q^S}{(b,q^{1-N}/z)_S}
 =\frac{(a)_S}{(b)_S}z^S
     \frac{(q^{1+N-S})_S}{(zq^{N-S})_S},
 \qquad -U\le S\le N .
\]
The last quotient is bounded uniformly for this range of \(S\).
For \(S\ge0\) this follows from \(N-S\ge0\) and \(|z|<1\).
For \(S=-h<0\), it is \((zq^N)_h/(q^{1+N})_h\).
For fixed \(S\) it tends to one. The ratios
\((a)_S z^S/(b)_S\) are absolutely summable over \(S\in\Z\).
Their positive tail decays with \(|z|^S\) and their negative
tail with \(|b/az|^{-S}=|T|^{-S}\). Combining the uniform estimate
on \(\mathcal H\) with \eqref{eq:uniformslice} therefore justifies
passage to the bilateral sum.

The normalizing factor at \(L=U\) is
\[
  (az/b)^U \frac{(q/a,q^{1+N})_U}{(q/b,zq^N)_U}.
\]
After division by it, the right-hand side of
\eqref{eq:finitesecond} becomes
\[
 \frac{(q/az,zq^N)_U}{(q/a,q^{1+N})_U}
 \frac{(az)_N}{(b)_N}\frac{(b/a)_J}{(z)_J}.
\]
Its limit, together with \eqref{eq:centerlimit} and \(az=b/T\),
gives \eqref{eq:second}.
\end{proof}

For \(m=1\), the kernel \(\mathcal K\) is \(1-t_1\). Dividing
\eqref{eq:second} by this factor gives Ramanujan's summation
\eqref{eq:ramanujan} with parameters \(a,b,z\) and \(z=b/(at_1)\).

If the argument \((b/a)^{|\bk|}\) is used instead, we absorb
\(T^{-|\bk|}\) into the kernel. The exponent of \(t_i\) in the
monomial multiplying the shifted-factorial quotients in
\eqref{eq:second} is then \(-i k_i-\sum_{j>i}k_j\).

\section{Summation at fixed total degree}\label{sec:total}

The total-degree coefficients of \eqref{eq:finitesecond} are
particularly simple.

\begin{lemma}\label{lem:homogeneous}
For each \(L\ge0\),
\begin{equation}
 \sum_{\substack{\bK\in\Z_{\ge0}^m\\|\bK|=L}}
      \mathcal H(\bK;\bv)=\frac{(T)_L}{(q)_L}.
 \label{eq:finitehomogeneous}
\end{equation}
\end{lemma}

\begin{proof}
Fix \(c,d\) at generic values and group \eqref{eq:finitesecond}
according to \(L\). The left-hand side is a triangular system
in the fixed-total sums, with nonzero diagonal coefficient at
\(L=J\). The scalar \(q\)-Pfaff--Saalsch\"utz sum \cite{GR} with upper
parameters \(T,d,q^{-J}\) and lower parameters \(cT,dq^{1-J}/c\)
shows that the values \((T)_L/(q)_L\) solve this system for all
\(J\ge0\). Uniqueness gives \eqref{eq:finitehomogeneous}.
\end{proof}

\begin{theorem}[Summation at fixed total degree and its application to multilateral series]\label{thm:slice}
For \(N\in\Z\) and \(0<|t_i|<1\) for all \(i\), we have
\begin{equation}
 \sum_{\substack{\bk\in\Z^m\\|\bk|=N}}\mathcal K(\bk;\bu,\bt)
      =\frac{(T)_\infty}{(q)_\infty \Omega}.
 \label{eq:slice}
\end{equation}
Consequently, if \(f\colon\Z\to\C\) is absolutely summable, then
\begin{equation}
 \sum_{\bk\in\Z^m}\mathcal K(\bk;\bu,\bt)\,f(|\bk|)
    =\frac{(T)_\infty}{(q)_\infty \Omega}\sum_{N\in\Z}f(N).
 \label{eq:lift}
\end{equation}
\end{theorem}

\begin{proof}
Apply \eqref{eq:center} to \eqref{eq:finitehomogeneous} with
\(L=J=mn+N\), this time with \(N\) fixed. For sufficiently large
\(n\), the finite domain is \(|\bk|=N\), \(k_i\ge-n\), and it
exhausts the entire slice. Equations \eqref{eq:centerlimit}
and \eqref{eq:uniformslice} give \eqref{eq:slice} by dominated
convergence. The uniform absolute bound on the slice sums and
\(\sum_N |f(N)|<\infty\) permit the grouping in \eqref{eq:lift}.
\end{proof}

The theorem is a determinant version of the passage from scalar
bilateral sums to \(A\)-type multilateral sums in
\cite[Lemmas~4.3 and~4.9]{MilneSchlosser}. The fixed-total
evaluations underlying those lemmas (Propositions~4.2 and~4.6 there)
have a shifted Vandermonde and factorials indexed by the individual
\(k_i\). In \eqref{eq:slice} the factorial indices are differences
\(k_i-k_j\), and the row determinant is \eqref{eq:detintro}.
We identify a common specialization in Section~\ref{sec:triples}.
Taking \(f(N)=(a)_N z^N/(b)_N\) and applying Ramanujan's
\({}_1\psi_1\) summation gives the following extension.

\begin{corollary}[A multivariate \({}_1\psi_1\) summation with an independent argument]\label{cor:total}
If \(|b/a|<|z|<1\) and \(0<|t_i|<1\) for every \(i\), then
\begin{equation}
 \sum_{\bk\in\Z^m}\mathcal K(\bk;\bu,\bt)
          \frac{(a)_{|\bk|}}{(b)_{|\bk|}}z^{|\bk|}
  =\frac{(az,q/az,b/a,T)_\infty}{(z,b/az,q/a,b)_\infty \Omega}.
 \label{eq:liftpsi}
\end{equation}
\end{corollary}

For \(m=1\), dividing \eqref{eq:liftpsi} by the kernel \(1-t_1\)
gives Ramanujan's summation \eqref{eq:ramanujan} with parameters
\(a,b,z\). The substitution \(z=b/aT\) recovers \eqref{eq:second}.
Conversely, \eqref{eq:slice} can be read from \eqref{eq:liftpsi}
by the specialization \(b=aq\) and extraction of the residue at
\(a=q^{-N}\). Indeed, \((a)_s/(aq)_s=(1-a)/(1-aq^s)\).
For \(N\ne0\), multiply the identity by
\((1-aq^N)/(1-a)\) and let \(a\to q^{-N}\). Only \(s=N\)
survives on the left. For \(N=0\) the ratio at \(s=0\) is one
and the other ratios tend to zero. The same operation on the
scalar \({}_1\psi_1\) yields \(z^N\), so the constant in
\eqref{eq:slice} is recovered. This argument uses
\(|q|<|z|<1\) and the uniform slice bound.

\begin{remark}[Convergence]\label{rem:convergence}
The conditions on the moduli in Theorem~\ref{thm:first} and
Corollary~\ref{cor:total} are sharp for generic nonterminating
parameters when \(m\ge2\). Along the diagonal \(\bk=h\one\),
the kernel is constant. The positive tail gives the condition
\(|x|<1\) in \eqref{eq:first}. The two diagonal tails in
\eqref{eq:liftpsi} give \(|b/a|<|z|<1\).

For the conditions on \(t_i\), take \(\bk=-h\mathbf e_i\).
The determinant term with the largest power of \(u_i q^{-h}\)
gives the leading term. Its cofactor is generically nonzero,
as is seen by setting all the \(t_j\)'s equal before testing
the cofactor. For pairs \(j<i\) the difference \(k_j-k_i\) is \(h\)
and the pair contributes \(t_i^h\) times a nonzero limiting
factor. For \(j>i\), \eqref{eq:pairreverse} gives \(q^h t_i^h\)
times a nonzero limiting factor. The leading \(q\)-powers cancel
after multiplication by \(\prod_{a<b}q^{-k_b}\). Thus
\(\mathcal K(-h\mathbf e_i)\) is asymptotic to a nonzero constant
times \(t_i^{(m-1)h}\). The individual row in \eqref{eq:first}
supplies a further \(t_i^h\), proving necessity there.
On the slice \(|\bk|=N\), set \(k_j=h\) for \(j\ne i\) and
\(k_i=N-(m-1)h\). Common translation reduces this ray to the
same negative axis with \(h\) replaced by \(mh-N\).
It follows that \(|t_i|<1\) is necessary for generic slice
convergence and hence for \eqref{eq:liftpsi}. For \(m=1\),
the slice consists of one term and its kernel is constant.
\end{remark}

A companion manuscript in preparation develops signed partition proofs
of Theorem~\ref{thm:slice} and \eqref{eq:first}. The proof of
Theorem~\ref{thm:slice} shifts one row parameter and then deletes a row
coefficientwise. The proof of \eqref{eq:first} uses a row-appending argument.

\section{Specializations of the determinantal row parameters}\label{sec:equal}

Put \(t_i=t\) for \(1\le i\le m\). Write
\(\theta(w)=\theta(w;q)=(w,q/w)_\infty\), and let
\(D_m(t)=\prod_{j=1}^m(1-t^j)\). In the determinant in
\eqref{eq:kernel} the factor \(1-t^{m+1-j}\) is common to column
\(j\). It follows that \(\mathcal K(\bk;\bu,\bt)/D_m(t)\) is
\begin{equation}
 \frac{\Delta(\bu q^{\bk})}{\Delta(\bu)}
 \prod_{i<j}q^{-k_j}t^{k_i-k_j}
             \frac{(u_i/tu_j)_{k_i-k_j}}
                  {(qtu_i/u_j)_{k_i-k_j}}.
 \label{eq:equal}
\end{equation}

\subsection{A special case of Aomoto's \texorpdfstring{\({}_1\psi_1\)}{1psi1} summation}
\label{subsec:aomoto-special}

Put \(B=xat\) in \eqref{eq:first}. After division by \(D_m(t)\), its
summand has the pair factors \eqref{eq:equal} and row factors
\(x^{k_i}(au_i)_{k_i}/(Bu_i)_{k_i}\).
This is Aomoto's bilateral \(A\)-type Jackson summand on the locus
\(B/a=xt\) \cite[Proposition~3.6, (3.12)--(3.13)]{ItoForrester}.
Section~\ref{sec:aomoto-full} gives the normalization explicitly and
derives the evaluation for arbitrary \(B\) in the convergence domain.

\subsection{Warnaar's \texorpdfstring{\({}_1\psi_1\)}{1psi1} summation}

Divide \eqref{eq:liftpsi} by \(D_m(t)\) and use \eqref{eq:equal}.
The product \((t^m)_\infty/D_m(t)\) can be written as
\[
 (qt^m)_\infty\prod_{i=1}^{m-1}\frac{(qt^i)_\infty}{(t^i)_\infty}.
\]
This gives precisely Warnaar's multivariate \({}_1\psi_1\) sum
\cite[p.~21]{Warnaar}. Equation \eqref{eq:liftpsi} extends Warnaar's
summation to independent row parameters, with \eqref{eq:slice} as
the underlying fixed-total evaluation. For an earlier occurrence of
the corresponding Jackson integral weight, see Aomoto
\cite[Eq.~(2.15)]{AomotoRootSystems}.

\section{Aomoto's \texorpdfstring{\({}_1\psi_1\)}{1psi1} summation by bilateralization}
\label{sec:aomoto-full}

Section~\ref{subsec:aomoto-special} recovers Aomoto's multivariate
\({}_1\psi_1\) summation under the restriction \(B/a=xt\). We now use
Cauchy's method of bilateralization to derive Aomoto's full summation,
with \(B/a\) free within the convergence domain.
Write \(B=axy\), so the restriction in Section~\ref{subsec:aomoto-special}
is \(y=t\). The factor in
Aomoto's product that is independent of the starting nodes can be
written as the quotient below.
\begin{equation}
 C(c)=\prod_{j=1}^m\frac{(ct^{j-1})_\infty}{(qt^j)_\infty},
 \qquad
 \frac{C(xy)}{C(x)C(y)}
 =\prod_{j=1}^m\frac{(qt^j,xyt^{j-1})_\infty}
                         {(xt^{j-1},yt^{j-1})_\infty}.
 \label{eq:aomoto-constant}
\end{equation}
We will obtain these three factors as limits of the \emph{same} finite
coefficient, with arguments \(xy,x,y\), respectively.
We first assume \(0<|t|<1\) and take all other parameters to be
generic. All vector inequalities below are componentwise, and
\(\bL<\bK\) means \(\bL\le\bK\) with \(\bL\ne\bK\).

\subsection{Rains's skew summation on a box}

We derive a box form of Rains's skew \(q\)-Pfaff--Saalsch\"utz
summation \cite[Corollary~4.9, Eq.~(4.30)]{RainsSkew}.
The sum is over \(0\le K_i\le J_i\) for each \(i\).

For \(\bw=\bv q^\bK\), the kernel \(\mathcal H\) of \eqref{eq:H}
with \(t_1=\cdots=t_m=t\) can be written as
\begin{align}
 d_i&=\prod_{s=1}^m\frac{v_s-w_i}{v_s-tw_i},\qquad
 \mathcal H(\bK;\bv)=
 \frac{\det_{i,j}[w_i^{m-j}(1-t^{m+1-j}d_i)]}{\Delta(\bw)}
 \prod_{i,j=1}^m\frac{(qt w_i/w_j)_{K_j}}{(q w_i/w_j)_{K_j}}.
 \label{eq:aomoto-kernel}
\end{align}
The change of form follows by splitting the shifted factorials at
\(K_i-K_j\). For example, the factor with indices \(i,j\) on the right is
\((qt v_i/v_j)_{K_i}(q v_i/v_j)_{K_i-K_j}/
((q v_i/v_j)_{K_i}(qt v_i/v_j)_{K_i-K_j})\).
Combining the corrections for \((i,j)\) and \((j,i)\), and reversing
the latter, gives the pair quotient in \eqref{eq:H} together with
\((w_i-w_j)/(v_i-v_j)\). These Vandermonde factors account for the
change of denominator from \(\Delta(\bv)\) to \(\Delta(\bw)\).
Define \(F_c(\mathbf0;\bv)=1\) and, for \(\bK\ne\mathbf0\),
\begin{equation}
 F_c(\bK;\bv)=
 \sum_{\mathbf0\le\bL<\bK}
 \frac{t^{|\bL|}-c^{|\bK-\bL|}}{1-t^{|\bK|}}\,
 F_c(\bL;\bv)\,\mathcal H(\bK-\bL;\bv q^{\bL}).
 \label{eq:aomoto-rec}
\end{equation}
Thus \(F_c\) is a polynomial in \(c\) with rational coefficients in the
nodes. It is unchanged by common scaling of the nodes. In particular
\(F_t=\mathcal H\), as proved below.

\begin{theorem}[A box form of Rains's skew \(q\)-Pfaff--Saalsch\"utz summation]
\label{thm:skew-box}
For \(\bJ\in\Z_{\ge0}^m\) and \(B=axy\),
\begin{equation}
 \sum_{\mathbf 0\le\bK\le\bJ} F_y(\bK;\bv)
 F_x(\bJ-\bK;\bv q^\bK)\,x^{|\bK|}
 \prod_{i=1}^m\frac{(av_i)_{K_i}}{(Bv_i)_{K_i}}
 = F_{xy}(\bJ;\bv)
 \prod_{i=1}^m\frac{(axv_i)_{J_i}}{(Bv_i)_{J_i}}.
 \label{eq:aomoto-box}
\end{equation}
\end{theorem}

\begin{proof}
We first use the Noumi--Sano eigenvalue formula to solve the operator
recurrence for \(F_c\). We then identify its coefficients at Macdonald
partition nodes with skew Macdonald polynomials and apply Rains's
summation there. Finally, rationality extends the finite identity
to generic starting nodes.

For a coefficient \(A\) write
\(\mathsf A(z)=\sum_{\bK\ge\mathbf0}z^{|\bK|}A(\bK;\bv)\shift^\bK\),
where \(\shift^\bK f(\bv)=f(\bv q^\bK)\).
In particular \(\mathsf{H}\) and \(\mathsf{F}_c\) correspond to \(\mathcal H\) and \(F_c\).
Put \(p=t^{-1}\). The inverse of \(\mathsf{H}(z)\) is \(\mathsf{N}(z)\) with coefficients
\begin{equation}
 N(\bK;\bv)=t^{m|\bK|}
 \frac{\Delta(\bv q^\bK)}{\Delta(\bv)}
 \prod_{i,j=1}^m\frac{(p v_i/v_j)_{K_i}}{(q v_i/v_j)_{K_i}}.
 \label{eq:aomoto-inverse}
\end{equation}
To check the normalization, take \(t_0=0,\ t_i=p\) in
\cite[Corollary~A.4, (A.9a)--(A.9b)]{MacdonaldJackson}. For an entry with lower
index \(\boldsymbol\ell\) and upper index \(\boldsymbol\ell+\bK\), set
\(v_i=u_iq^{\ell_i}\). Multiply both inverse matrices entrywise by
\[
 (q^{m-1}t^m)^{|\bK|}\prod_{i<j}
 q^{-K_j}t^{K_i-K_j}\frac{(p v_i/v_j)_{K_i-K_j}}{(qt v_i/v_j)_{K_i-K_j}}.
\]
The multiplier for consecutive steps is multiplicative by the splitting
identity. Hence inversion is preserved. The first array becomes \eqref{eq:aomoto-kernel}
and the second gives \eqref{eq:aomoto-inverse}. In the second array, reversal
of the factors of index \(K_j-K_i\) leaves the multiplier
\((w_i-w_j)/(v_i-v_j)\) for each pair after distributing
\(q^{(m-1)|\bK|}=\prod_{i<j}q^{K_i+K_j}\).
Inversion of the arrays gives inversion of the operators, since the
two inverse identities hold in either order.

Let \(\langle \lambda\rangle=(p^{m-i}q^{\lambda_i})_{i=1}^m\) and
\[
 \xi_i=t^{m-1}\langle\lambda\rangle_i
 =t^{m-1}p^{m-i}q^{\lambda_i}=t^{i-1}q^{\lambda_i}.
\]
The Noumi--Sano eigenvalue formula \cite[(5.16)--(5.17)]{NoumiSano}, with
parameters \(q,p\) and argument \(t^m z\), gives
\[
 \mathsf{N}(z)P_\lambda=P_\lambda\prod_i
 \frac{(z\xi_i)_\infty}{(tz\xi_i)_\infty},
 \qquad P_\lambda=P_\lambda(\bv;q,p).
\]
The recurrence \eqref{eq:aomoto-rec} says \(\mathsf{F}_c(z)\mathsf{H}(cz)=\mathsf{F}_c(tz)\mathsf{H}(z)\).
Multiply on the right by \(\mathsf{N}(cz)\).
Write \(n_\lambda(z)=\prod_i(z\xi_i)_\infty/(tz\xi_i)_\infty\)
for the eigenvalue of \(\mathsf N(z)\) on \(P_\lambda\).
Since \(\mathsf H(z)=\mathsf N(z)^{-1}\), applying the recurrence to
\(P_\lambda\) gives
\[
 \mathsf F_c(z)P_\lambda
 =\frac{n_\lambda(cz)}{n_\lambda(z)}\,\mathsf F_c(tz)P_\lambda.
\]
Thus each iteration multiplies by a scalar. The product of these
scalars telescopes, and \(\mathsf F_c(0)=1\) gives
\begin{equation}
 \mathsf{F}_c(z)P_\lambda=P_\lambda\prod_i
 \frac{(cz\xi_i)_\infty}{(z\xi_i)_\infty}.
 \label{eq:aomoto-eigen}
\end{equation}
At each degree in \(z\), the finitely many shifted points
\(\bv q^\bK\) lie in distinct permutation orbits for generic \(\bv\).
By interpolation in the elementary symmetric functions, one can
prescribe arbitrary values at these points. Testing an operator on a
symmetric polynomial that is \(1\) at one shifted point and \(0\)
at the others determines the corresponding shift coefficient.
Thus equality on symmetric polynomials implies equality of the rational
shift coefficients. It follows that the operators commute and
\(\mathsf{F}_t(z)=\mathsf{H}(z)\).
For \(m=1\), the \(q\)-binomial theorem applied to
\eqref{eq:aomoto-eigen} gives \(F_c(K;v)=(c)_K/(q)_K\).

\smallskip
\noindent\textit{Passage to skew polynomials.}
Choose a partition \(\mu\) with all adjacent gaps greater than \(|\bJ|\)
and set \(\bv=\langle \mu\rangle\).
These gaps ensure that \(\mu+\bK\) is a partition for every nonnegative
shift \(\bK\) of total degree at most \(|\bJ|\), as required for the
coefficient comparison below.
We use the monic Macdonald polynomials \(P_\lambda\) and their duals
\(Q_\lambda\). Writing \(E_\nu=P_\nu(\langle 0\rangle;q,p)\), we have
for \(\mathbf0\le\bK\le\bJ\)
\begin{equation}
 F_c(\bK;\langle \mu\rangle)=
 t^{(m-1)|\bK|}\frac{E_{\mu+\bK}}{E_\mu}
 Q_{\mu+\bK\,/\,\mu}\!\left[\frac{1-c}{1-p};q,p\right].
 \label{eq:aomoto-skew}
\end{equation}
We use plethystic bracket notation as in \cite[Sec.~2.3]{WarnaarSelberg}.
In particular, evaluation at the alphabet \((1-c)/(1-p)\) means
substituting \((1-c^r)/(1-p^r)\) for the \(r\)-th power sum, for each
\(r\ge1\). To see \eqref{eq:aomoto-skew}, evaluate \eqref{eq:aomoto-eigen} at
\(\langle \mu\rangle\) and divide by \(E_\lambda\). Evaluation symmetry
\cite[(2.8)]{WarnaarSelberg} changes \(P_\lambda(\langle \nu\rangle)/E_\lambda\) to
\(P_\nu(\langle \lambda\rangle)/E_\nu\). The product on the right of
\eqref{eq:aomoto-eigen} is the Cauchy kernel at \(\langle \lambda\rangle\) and
\(zt^{m-1}(1-c)/(1-p)\). For \(X=\langle \lambda\rangle\) and \(Y=zt^{m-1}(1-c)/(1-p)\) we have
by \cite[(2.5)--(2.7)]{WarnaarSelberg}
\[
 P_\mu(X)\sum_\eta P_\eta(X)Q_\eta[Y]
 =\sum_\nu P_\nu(X)Q_{\nu/\mu}[Y].
\]
In the coordinates \(X_m\) and \(X_i/X_{i+1}\), the points
\(X=\langle\lambda\rangle\) form a Cartesian product of infinite sets,
since the last part and the successive gaps of \(\lambda\) vary
independently. Applying one-variable polynomial uniqueness in each
coordinate shows that these points are Zariski dense. Comparing the coefficients of
\(P_{\mu+\bK}(X)\) through degree \(|\bJ|\) in \(z\) gives \eqref{eq:aomoto-skew}.
Each adjacent gap of \(\mu+\bK\) exceeds \(|\bJ|-|\bK|=|\bJ-\bK|\)
when \(\bK\le\bJ\), so the same argument applies at \(\mu+\bK\)
through degree \(|\bJ-\bK|\).

\noindent\textit{Applying Rains's summation.}
Write \([A]_\nu=\prod_i(Ap^{1-i})_{\nu_i}\) and abbreviate
\(Q_{\nu/\mu}[X;q,p]\) to \(Q_{\nu/\mu}[X]\).
Rains \cite[Corollary~4.9, (4.30)]{RainsSkew}, in the \(Q\)-normalization of
Warnaar \cite[(2.5)]{WarnaarPieri}, gives
\begin{align*}
 &\sum_{\mu\subseteq\nu\subseteq\lambda}
 \frac{[A]_\nu}{[D]_\nu}\,
 Q_{\lambda/\nu}\!\left[\frac{A-E}{1-p}\right]
 Q_{\nu/\mu}\!\left[\frac{E-D}{1-p}\right]
 =
 \frac{[A]_\mu[E]_\lambda}{[E]_\mu[D]_\lambda}\,
 Q_{\lambda/\mu}\!\left[\frac{A-D}{1-p}\right].
\end{align*}
Take \(\lambda=\mu+\bJ,\ \nu=\mu+\bK\) and
\[
 A=a p^{m-1},\qquad E=Ax,\qquad D=Axy.
\]
Every \(\bK\) in the box is allowed because of the gaps in \(\mu\).
Homogeneity supplies \(A^{|\bJ|}x^{|\bK|}\) on the left,
and \([A]_{\mu+\bK}/[A]_\mu=\prod_i(av_i)_{K_i}\).
In particular, on dividing the factorial weights by
\([A]_\mu/[D]_\mu\) the two resulting quotients are
\[
 \frac{[A]_\nu[D]_\mu}{[D]_\nu[A]_\mu}
 =\prod_i\frac{(a v_i)_{K_i}}{(B v_i)_{K_i}},\qquad
 \frac{[E]_\lambda[D]_\mu}{[D]_\lambda[E]_\mu}
 =\prod_i\frac{(ax v_i)_{J_i}}{(B v_i)_{J_i}}.
\]
The two prefactors from \eqref{eq:aomoto-skew} telescope as follows.
\[
 \left(t^{(m-1)|\bK|}\frac{E_\nu}{E_\mu}\right)
 \left(t^{(m-1)|\bJ-\bK|}\frac{E_\lambda}{E_\nu}\right)
 =t^{(m-1)|\bJ|}\frac{E_\lambda}{E_\mu}.
\]
The right-hand side is the prefactor for
\(F_{xy}(\bJ;\langle\mu\rangle)\). Cancelling the common factors gives
\eqref{eq:aomoto-box} at \(\bv=\langle \mu\rangle\).
These nodes are Zariski dense even with the gap condition, since
\(\mu_m\) and the successive gaps vary independently over integer tails.
Equivalently, clear denominators and use polynomial uniqueness in
\(v_m\) and the successive ratios \(v_i/v_{i+1}\).
This proves \eqref{eq:aomoto-box} for arbitrary generic nodes \emph{before} any
limit is taken. Since it is rational, the identity also holds at exceptional
values of \(t\) wherever the finite expressions are defined.\qedhere
\end{proof}

For \(m=1\), divide \eqref{eq:aomoto-box} by \((x)_J/(q)_J\) and
reverse \((x)_{J-K}/(q)_{J-K}\). The result is the
ordinary \(q\)-Pfaff--Saalsch\"utz summation with upper parameters \(av,y,q^{-J}\)
and lower parameters \(axyv,q^{1-J}/x\).
In higher rank \eqref{eq:aomoto-box} is a form of Rains's skew summation.
The finite coefficient on the right generally remains a skew evaluation.

\subsection{The coefficient limit}

In this section write \(\Omega_t(\bv)=\Omega(\bv,(t,\ldots,t);q)\).
At partition nodes used to prove \eqref{eq:aomoto-box}, the adjacent ratios
satisfy \(t v_i/v_{i+1}\in q^\Z\). We apply the limit only after
passing to unrestricted nodes in the finite identity.
Fix nonzero \(u_i\) with \(u_i/u_j,tu_i/u_j\notin q^\Z\) for \(i\ne j\).
Bounds in this section are uniform on the lattice
\(\bv=\bu q^{\boldsymbol\ell}\), \(\boldsymbol\ell\in\Z^m\).

The starting point of one of the finite coefficients in the
bilateralization below is \(\bu q^{\bk}\), which varies with the
summation index \(\bk\). Uniformity over the lattice allows us to
bound this coefficient by a single constant when applying Tannery's
theorem.

\begin{lemma}[Limit of the skew summation coefficients]\label{lem:skew-limit}
For \(|c|<1\), \(F_c(\bK;\bv)\) is bounded independently of
\(\bK\ge\mathbf0\) and \(\boldsymbol\ell\). For fixed \(\bv\) on this lattice
and fixed \(\bk\in\Z^m\),
\begin{equation}
 \lim_{n\to\infty}F_c(n\one+\bk;\bv)=
 C(c)\,\Omega_t(\bv q^\bk).
 \label{eq:aomoto-limit}
\end{equation}
\end{lemma}

\begin{proof}
First, \(\mathcal H\) is uniformly bounded. In \eqref{eq:aomoto-kernel}, each \(d_i\)
is bounded, and \(|w_i-w_j|\) is bounded below by a positive constant
times \(\max(|w_i|,|w_j|)\). Each Vandermonde monomial is bounded by the
product of these maxima. Each factorial quotient is a partial product
of \((1-tz)/(1-z)\) along a geometric progression. At the large end its
factors tend to \(t\), and at the small end they differ from \(1\) by a
summable sequence. The finitely many intermediate factors are bounded.
For \(i=j\) the progression starts at \(q\).
For \(\bK=n\one+\bk\) every \(d_i\) tends to \(1\), and hence
\begin{equation}
 \lim_{n\to\infty}\mathcal H(n\one+\bk;\bv)=
 D_m(t)\,\Omega_t(\bv q^\bk).
 \label{eq:aomoto-Hlim}
\end{equation}

For the inverse we claim \(|N(\bK;\bv)|\le M|t|^{|\bK|}\).
Here \(M\) is uniform on the lattice. With \(h_+=\max(h,0)\), set
\[
 e_{ij}=\min\{K_i,(\ell_j-\ell_i)_+\},\qquad e=\sum_{i,j}e_{ij}.
\]
The factorial product in \eqref{eq:aomoto-inverse} is bounded by
\(M_1|qt|^{-e}\). Indeed, for negative exponents of \(q\) one extracts
\(p/q\) from each factor and the residual partial products are bounded.
For each pair,
\[
 \min(\ell_i+K_i,\ell_j+K_j)-\min(\ell_i,\ell_j)
 \ \ge\ e_{ij}+e_{ji}.
\]
Thus the Vandermonde quotient is bounded by \(M_2|q|^e\).
Use \(e\le(m-1)|\bK|\) to obtain the asserted estimate.

Now iterate the recurrence for \(\mathsf{F}_c\) and use commutativity to write
\begin{equation}
 \mathsf{F}_c(z)=\mathsf{B}_c(z)\mathsf{H}(z),\qquad
 \mathsf{B}_c(z)=
 \prod_{r=1}^\infty\mathsf{H}(t^r z)
 \prod_{r=0}^\infty\mathsf{N}(ct^r z).
 \label{eq:aomoto-operator-product}
\end{equation}
The coefficients \(B_c(\bL;\bv)\) of \(\mathsf{B}_c\) satisfy
\(\sum_{\bL\ge\mathbf0}\sup_{\bv}|B_c(\bL;\bv)|<\infty\).
Indeed, the sum of the coefficient suprema is submultiplicative
because every shift stays on the lattice. At \(|z|=1\) the norms of the
nonconstant parts in the two products are bounded respectively by
\[
 M_3\big((1-|t|^r)^{-m}-1\big),\qquad
 M\big((1-|c|\,|t|^{r+1})^{-m}-1\big).
\]
Both series over their indicated ranges of \(r\) converge.
Consequently convolution with \(\mathcal H\) gives the uniform bound on \(F_c\).

In fact, the coefficient of \(\shift^{n\one+\bk}\) in \eqref{eq:aomoto-operator-product} gives
\[
 F_c(n\one+\bk;\bv)=\sum_{\mathbf0\le\bL\le n\one+\bk}
 B_c(\bL;\bv)\,\mathcal H(n\one+\bk-\bL;\bv q^{\bL}).
\]
For every fixed \(\bL\) the last factor has the same limit by
\eqref{eq:aomoto-Hlim}, since \((\bv q^\bL)q^{\bk-\bL}=\bv q^\bk\). Dominated convergence
therefore gives \(D_m(t)\Omega_t(\bv q^\bk)\) times the sum of the
coefficients of \(\mathsf{B}_c(1)\). For \(|z|<1\), \eqref{eq:aomoto-operator-product} gives \(\mathsf{B}_c(z)=\mathsf{F}_c(z)\mathsf{N}(z)\).
Multiplying the two eigenvalues on the constant polynomial \(1\) gives
\[
 (\mathsf{B}_c(z)\,1)(\bv)
 =\prod_{j=1}^m\frac{(czt^{j-1})_\infty}{(zt^j)_\infty}
 \ \longrightarrow\ \frac{C(c)}{D_m(t)}
 \qquad(z\to1).
\]
The common \((z)_\infty\) factors have cancelled before taking the limit.
Absolute summability identifies the limit with \((\mathsf{B}_c(1)\,1)(\bv)\).
This proves \eqref{eq:aomoto-limit}.
\end{proof}

\smallskip
\noindent\textit{An interpretation using only the determinant.}
For a positive integer \(r\), \eqref{eq:aomoto-eigen} telescopes to
\[
 \mathsf{F}_{t^r}(z)=\mathsf{H}(t^{r-1}z)\cdots\mathsf{H}(tz)\mathsf{H}(z).
\]
In particular, for \(c=t^2\), we have
\[
 F_{t^2}(\bK;\bv)=\sum_{\mathbf0\le\bL\le\bK}t^{|\bL|}
 \mathcal H(\bL;\bv)\mathcal H(\bK-\bL;\bv q^\bL).
\]
The extra freedom comes from composing the finite kernels. In the
centered limit the last kernel accounts for the dependence on the
shifted nodes, and the preceding kernels contribute a scalar.

\subsection{The bilateral evaluation and its convergence}

Put \(W_t(\bk;\bu)=\Omega_t(\bu q^\bk)/\Omega_t(\bu)\).
Splitting and reversing the two factors for each pair shows that
\(W_t\) is the right-hand side of \eqref{eq:equal}. In particular,
it is \(\mathcal K(\bk;\bu,(t,\ldots,t))/D_m(t)\).

\begin{theorem}[Aomoto's full multivariate \({}_1\psi_1\) summation]
\label{thm:aomoto-full}
Let \(B=axy\) and take generic nonzero parameters \(a,x,y,t,u_1,\ldots,u_m\).
Then the series below converges absolutely precisely when
\begin{equation}
 \max(|x|,|y|)\max(1,|t|)^{m-1}<1.
 \label{eq:aomoto-domain}
\end{equation}
On this domain it has the evaluation
\begin{equation}
 \sum_{\bk\in\Z^m} W_t(\bk;\bu)\,x^{|\bk|}
 \prod_{i=1}^m\frac{(a u_i)_{k_i}}{(B u_i)_{k_i}}
 =
 \frac{C(xy)}{C(x)C(y)\,\Omega_t(\bu)}
 \prod_{i=1}^m\frac{\theta(a x u_i)}
 {(B u_i,q/(a u_i))_\infty}.
 \label{eq:aomoto-product}
\end{equation}
\end{theorem}

\begin{proof}
First suppose \(0<|t|,|x|,|y|<1\). Take
\(au_i,Bu_i\notin q^\Z\) in addition to the lattice exclusions
in Lemma~\ref{lem:skew-limit}.
Set \(\bJ=(n+N)\one,\ \bK=n\one+\bk,\ \bv=\bu q^{-n}\)
in \eqref{eq:aomoto-box}, and divide by
\(\prod_i x^n(a v_i)_n/(B v_i)_n\).
The remaining row factors on the left are precisely those in
\eqref{eq:aomoto-product}. The product on the right becomes
\[
 \prod_{i=1}^m
 \frac{(q/(a x u_i))_n}{(q/(a u_i))_n}
 \frac{(a x u_i)_N}{(B u_i)_N}.
\]
As \(n,N\to\infty\), scale invariance and \eqref{eq:aomoto-limit} give
\begin{align*}
 F_y(n\one+\bk;\bu)&\longrightarrow C(y)\,\Omega_t(\bu q^\bk),\\
 F_x(N\one-\bk;\bu q^\bk)&\longrightarrow C(x)\,\Omega_t(\bu),\\
 F_{xy}((n+N)\one;\bu)&\longrightarrow C(xy)\,\Omega_t(\bu).
\end{align*}
Both finite coefficients on the left are uniformly bounded, including
when the starting point of the second one varies with \(\bk\).
For \(k_i\ge0\), the row contributes \(O(|x|^{k_i})\).
For \(k_i=-h<0\), reversal gives
\[
 x^{-h}\frac{(a u_i)_{-h}}{(B u_i)_{-h}}
 =y^h\frac{(q/(B u_i))_h}{(q/(a u_i))_h}.
\]
Extending by zero off the box gives a summable majorant proportional to
\(\prod_i |x|^{(k_i)_+}|y|^{(-k_i)_+}\).
Tannery's theorem permits the joint limit along any path with
\(n,N\to\infty\). Dividing by \(C(x)C(y)\Omega_t(\bu)^2\) now gives
\eqref{eq:aomoto-product}.

For arbitrary nonzero \(t\), include the Vandermonde ratio in the
pair factors of \eqref{eq:equal}. The factor for \(U=u_i/u_j\) and
\(d=k_i-k_j\) becomes
\[
 G_U(d)=\frac{1-Uq^d}{1-U}\,t^d\frac{(U/t)_d}{(qtU)_d}.
\]
Reversal gives \(G_U(-h)=G_{1/U}(h)\) for \(h\ge0\), while
\[
 t^{-h}G_U(h)\longrightarrow
 \frac{(U/t)_\infty}{(1-U)(qtU)_\infty}.
\]
For generic data this constant is finite and nonzero. The bound
\(G_U(d)=O(|t|^{|d|})\) holds locally uniformly away from the poles.
Together with the row bounds and
\(\sum_{i<j}|k_i-k_j|\le(m-1)\sum_i|k_i|\), this proves absolute
and locally uniform convergence on \eqref{eq:aomoto-domain} off
the poles. For fixed \(x,y\) the admissible nonzero \(t\)'s form a
connected region. The identity therefore extends meromorphically
throughout this region. The quotient on the right is interpreted
after cancellation at removable singularities.

For \(|t|\le1\), the magnitudes along the rays \(\bk=\pm h\one\)
are asymptotic to nonzero constants times \(|x|^{mh}\) and
\(|y|^{mh}\), respectively. For \(|t|>1\), use
\(\bk=\pm h\mathbf e_i\), where \(\mathbf e_i\) is a coordinate vector.
The corresponding rates are \((|x||t|^{m-1})^h\) and
\((|y||t|^{m-1})^h\). If \eqref{eq:aomoto-domain} fails, the summand
along one of these rays fails to tend to zero. This proves necessity
for generic parameters.
\end{proof}

\medskip
\noindent\textit{Factorization in the bilateral limit.}
The two finite coefficients in the box form of Rains's identity are
associated with the skew Macdonald polynomial evaluations in
\eqref{eq:aomoto-skew}, for which no general product formula is known.
Remarkably, both coefficients factorize explicitly in the bilateral
limit by Lemma~\ref{lem:skew-limit}. After normalization, the dependence
of these limits on the summation indices is carried by the pairwise
factors \(G_{u_i/u_j}(k_i-k_j)\). Together with the one-variable
shifted-factorial ratios and powers of \(x\), these give the product
form of Aomoto's summand.

\subsection{Comparison with the Jackson integral}

In the notation of Ito and Forrester
\cite[Proposition~3.6, (3.12)--(3.13)]{ItoForrester} put
\(t_{\mathrm{IF}}=1/t=q^\tau\), \(b_1=a\), \(a_1=q/B\),
and \(q^\alpha=xt^{m-1}\), with starting point \(\bu\).
Divide \(I(\bu)\) by \((1-q)^m\Phi(\bu)\Delta(\bu)\),
using their notation for the integrand. The one-variable products
give the row ratios in \eqref{eq:aomoto-product}. For \(i<j\) put \(R=u_j/u_i\)
and \(d=k_i-k_j\). Including the Vandermonde and assigning
\(t^{k_i+k_j}\) from the row powers to the pair gives the factor
\[
 t^{k_i+k_j}t^{-2k_i}
 \frac{1-Rq^{-d}}{1-R}\frac{(R/t)_{-d}}{(qtR)_{-d}}
 =G_{1/R}(d).
\]
On the product side the corresponding factor is
\[
 \frac{\theta(R)}{\theta(R/t)}
 \frac{(R/t)_\infty}{(1-R)(qtR)_\infty}
 =\frac{(qR,q/R)_\infty}{(qtR,qt/R)_\infty}.
\]
The constant in their (3.13), divided by \((1-q)^m\), is
\(\bigl((q)_\infty/(qt)_\infty\bigr)^m C(xy)/(C(x)C(y))\).
Its first factor supplies the diagonal terms of \(1/\Omega_t(\bu)\).
The remaining single-row factors are those in \eqref{eq:aomoto-product}.
Their sufficient condition (3.4) becomes
\[
 \max(|x|,|y|)\max(|t|,|t|^{-1})^{m-1}<1,
\]
which lies in \eqref{eq:aomoto-domain}.
See also Aomoto's formula for the symmetric connection function
\cite{Aomoto}. For \(m=1\), \eqref{eq:aomoto-product} is Ramanujan's
\eqref{eq:ramanujan} with parameters \(au_1,Bu_1,x\).
For \(y=t\) we have
\(C(xt)/(C(x)C(t))=(xt^m)_\infty/((x)_\infty D_m(t))\).
Thus \eqref{eq:aomoto-product} agrees with Theorem~\ref{thm:first} when
the row parameters coincide.

\smallskip
\noindent\textit{Relation to the first terminating sum.}
Assume \(0<|t|,|x|,|y|<1\) and take \(\bv\) as in
Lemma~\ref{lem:skew-limit}. In \eqref{eq:aomoto-box} take \(\bJ=N\one\)
and let \(N\to\infty\) with the lower endpoint fixed.
By \eqref{eq:aomoto-limit}, both \(F_x\) and \(F_{xy}\) contribute the common
factor \(\Omega_t(\bv)\), which cancels. The same bound on the positive
tail gives
\[
 \sum_{\bK\ge\mathbf0}F_y(\bK;\bv)x^{|\bK|}
 \prod_i\frac{(av_i)_{K_i}}{(Bv_i)_{K_i}}
 =\frac{C(xy)}{C(x)}\prod_i\frac{(axv_i)_\infty}{(Bv_i)_\infty}.
\]
The corresponding partition identity follows separately from the
Pieri formula of Lascoux and Warnaar
\cite[Corollary~5.2, (5.4)]{LascouxWarnaar}, using their principal
specialization (4.6). Take \(p=t^{-1}\) as the Macdonald parameter
and \((1,t,\ldots,t^{m-1})\) as the alphabet. The four parameters
in their formula are \(x,axyp^{m-1},xy,axp^{m-1}\), respectively.
For fixed \(\mu\), the sum is over partitions \(\lambda\supseteq\mu\) of
length at most \(m\). Its coefficients use the skew-polynomial expression
on the right of \eqref{eq:aomoto-skew} with \(\bK=\lambda-\mu\).
The nodes \(\bv=\langle\mu\rangle\) satisfy
\(t v_i/v_{i+1}=q^{\mu_i-\mu_{i+1}}\) for \(i<m\).
For \(m>1\) these nodes lie outside the lattice hypothesis of
Lemma~\ref{lem:skew-limit}.

At \(y=t\), the same one-sided evaluation follows from
\eqref{eq:finitefirst} with equal row parameters and \(w=ax\).
The complementary factorial quotients are uniformly bounded and
tend to \(1\) for each fixed \(\bK\) as \(J\to\infty\).
The finite domains are a box in \eqref{eq:aomoto-box} and a simplex
in \eqref{eq:finitefirst}.

\section{A two-block bilateral summation}\label{sec:two-block}

To apply the determinant method to \eqref{eq:kernel}, we group the
rows so that the factorial quotients coupling different groups
cancel. We introduce an independent parameter recording the total
degree. Let \(m,n\ge1\), put \(N=m+n\), and set
\(t_i=t\) for \(i\le m\) and \(t_i=s\) for \(i>m\), where \(qts=1\).
We consider the sum
\begin{equation}
 \mathcal S_{m,n}(\zeta)=
 \sum_{\bk\in\Z^N}\mathcal K(\bk;\bu,\bt)
   (\zeta x)^{|\bk|}\prod_{i=1}^N
     \frac{(a u_i)_{k_i}}{(x a t_i u_i)_{k_i}}.
 \label{eq:two-block-sum}
\end{equation}
Here \(x\) in the row factorials is independent of the marker \(\zeta\).
The relation \(qts=1\) cancels the factorial quotients for pairs of
indices in different blocks. Expanding in complementary minors gives
Schur polynomial insertions in the two remaining \(A\)-type sums.
These block moments can be evaluated through Kaneko's Macdonald
polynomial integral.

Use the block data \((r,d,w,y;\mathbf b)\) given by
\[
 (m,n,t,s;(u_1,\ldots,u_m)),\qquad
 (n,m,s,t;(u_{m+1},\ldots,u_N)).
\]
Thus \(r\) is the size of the block, \(d\) is the size of the opposite
block, and \(qwy=1\). For each block put
\begin{gather*}
 h=w^{-1},\qquad c=xw,\qquad C=c/q,\qquad z=\zeta x y^d,\\
 \Omega_w=\Omega(\mathbf b,(w,\ldots,w);q)
 =\prod_{i,j=1}^r\frac{(qw b_i/b_j)_\infty}{(q b_i/b_j)_\infty}.
\end{gather*}
Define
\begin{equation}
 \mathcal A_w=
 \frac{1}{\Omega_w}\prod_{j=1}^r
   \frac{(qw^j,xw^j)_\infty}{(zw^{r-j},xw^j/z)_\infty}
 \prod_{i=1}^r
   \frac{\theta(a z b_i)}{(ca b_i,q/a b_i)_\infty}.
 \label{eq:two-block-aomoto}
\end{equation}
For a partition \(\kappa\) of length at most \(r\), set
\([B]_\kappa=\prod_{i=1}^r(Bh^{1-i})_{\kappa_i}\).
The functional \(\mathcal M_w\) on symmetric polynomials in
\(r\) variables takes the following values on the monic Macdonald basis.
\begin{equation}
 \mathcal M_w(P_\kappa)=
 (aC)^{-|\kappa|}P_\kappa(1,h,\ldots,h^{r-1};q,h)
       \frac{[z]_\kappa}{[zh^{r-1}/C]_\kappa}.
 \label{eq:two-block-moment}
\end{equation}
In particular \(\mathcal M_w(s_\lambda)\), with \(s_\lambda\) the Schur
polynomial, is a finite sum obtained by expanding \(s_\lambda\) in
the \(P_\kappa(\,\cdot\,;q,h)\).

\begin{theorem}[A two-block summation in terms of Aomoto evaluations and Kaneko moments]\label{thm:two-block}
For generic nonzero parameters, \eqref{eq:two-block-sum} converges
absolutely precisely when
\begin{equation}
 L^N<|\zeta|<\frac{1}{|x|B_*},
 \qquad L=\max(|t|,|s|),
 \label{eq:two-block-domain}
\end{equation}
where
\[
 B_*=\max\bigl\{|s|^n\max(1,|t|)^{m-1},\
                 |t|^m\max(1,|s|)^{n-1}\bigr\}.
\]
For \(\lambda\subseteq(n^m)\) let
\(\mu=(m-\lambda_n',\ldots,m-\lambda_1')\), with zero parts appended
to the conjugate \(\lambda'\) as needed. On \eqref{eq:two-block-domain},
\begin{align}
 \mathcal S_{m,n}(\zeta)
  &=\frac{\mathcal A_t\mathcal A_s}
           {\displaystyle\prod_{1\le i\le m<j\le N}(u_i-u_j)}
     \mathcal R_{m,n}(\zeta), \label{eq:two-block-evaluation}\\
 \mathcal R_{m,n}(\zeta)
  &= \sum_{\lambda\subseteq(n^m)}
       (-1)^{mn-|\lambda|}
       \mathcal M_t(s_\lambda)\mathcal M_s(s_\mu)
       \prod_{i=1}^m(1-t^{\lambda_i+m-i+1})
                 \prod_{j=1}^n(1-s^{\mu_j+n-j+1}).
 \label{eq:two-block-finite}
\end{align}
This evaluation is generically nonzero.
\end{theorem}

\begin{proof}
For \(i\le m<j\) the two arguments \(u_i/s u_j\) and \(qt u_i/u_j\)
coincide. Collecting the powers of \(q\) and \(t_j\) that multiply the
pair quotients gives the row \(i\) argument
\(\zeta x q^{1-i}t_i^{1-i}\prod_{j>i}t_j\). With the local notation of
one block, put \(p=qw^2\), \(v=zw^{r-1}\) and \(U_i=b_iq^{k_i}\).
Its row arguments are \(\rho_i=v p^{-(i-1)}\). For the first block
the opposite rows contribute \(y^d\), and for the second block they
contribute \((qw)^{-d}=y^d\) from the shift in row number.
Including the Vandermonde in the block gives the weight
\begin{equation}
 W_w(\bk)=\Delta(\mathbf U)
 \prod_{i<j}\frac{(b_i/wb_j)_{k_i-k_j}}{(qw b_i/b_j)_{k_i-k_j}}
 \prod_{i=1}^r\frac{(a b_i)_{k_i}}{(ca b_i)_{k_i}}\rho_i^{k_i}.
 \label{eq:two-block-weight}
\end{equation}

The determinant expansion by the first \(m\) rows produces
alternants in the two blocks. Upon division by the respective
Vandermondes, their polynomial insertions have degree at most \(d\)
in each variable of the block of size \(r\).
Write \(Q=|q|\), \(W=|w|\) and \(b_+=\max(b,0)\).
The one-body quotients in \eqref{eq:two-block-weight} are bounded
by constants times \(|c|^{(-k_i)_+}\), and the pair quotients by
constants times \(|p|^{(k_j-k_i)_+}\), by the reversal formula for
negative indices. Including the Vandermonde and insertion gives a
majorant proportional to
\[
 \prod_{i=1}^r|\rho_i|^{k_i}|c|^{(-k_i)_+}Q^{d\min(k_i,0)}
 \prod_{i<j}|p|^{(k_j-k_i)_+}Q^{\min(k_i,k_j)} .
\]
The exponents are linear on cones of fixed index signs and order.
For a ray moving \(\ell\) indices forward or backward the two rates are
\begin{equation}
 |v|^\ell W^{-\ell(\ell-1)},\qquad
 \left(\frac{|c|}{Q^d|v|}\right)^\ell W^{\ell(2r-\ell-1)}.
 \label{eq:two-block-rays}
\end{equation}
Indeed, on a forward ray indexed by a subset \(J\), the \(|p|\) factors
from pairs with \(i\notin J,\ j\in J,\ i<j\) leave a power
\(-\binom{\ell}{2}\) of \(|p|\) after combining with the row arguments.
The Vandermonde contributes \(Q^{\binom{\ell}{2}}\).
On the backward ray the combined power of \(|p|\) is
\(\ell(r-1)-\binom{\ell}{2}\).
The Vandermonde contributes the inverse power of \(Q\), with a further
\(Q^{-d\ell}\) from the insertion. Integer gaps between successive
ordered indices and zero parametrize each cone by nonnegative
multiples of its rays. Hence the majorant sums if the rates are less
than one.

These rates also give necessity for the full summand. Moving only
the indicated rows forward or backward selects, in its leading
term, the lowest or highest \(\ell\) column degrees. The resulting
coefficient is a product of two minors in the starting nodes.
In either minor distinct permutations give distinct monomials,
with nonzero coefficients for generic \(t\) and \(s\). The factorial
quotients attain the indicated geometric rates.
Thus a rate at least one violates the term test. The strict bounds
from \eqref{eq:two-block-rays} are
\[
 W^{d+1}\max(1,W^{r-1})<|\zeta|<
   \frac{1}{|x|\,|y|^d\max(1,W)^{r-1}} .
\]
Their intersection is \eqref{eq:two-block-domain}, since
\(|ts|=|q|^{-1}>1\). This justifies summation of the Laplace expansion
on a common absolute-convergence domain.

The sum of \(W_w\) is \(\Delta(\mathbf b)\mathcal A_w\) by Aomoto's
formula \eqref{eq:aomoto-product}, with row parameter \(w\), argument
\(z\), and \(B=ca\). The strict block bounds above imply
\eqref{eq:aomoto-domain} with \(x=z\) and \(y=c/z\) in that formula. For the polynomial insertions we use Kaneko's
bilateral Jackson integral \cite[Theorem~5.1]{KanekoSelberg}.
To match its weight, for \(\ell=k_i-k_j\) write
\[
 \frac{(b_i/wb_j)_\ell}{(qw b_i/b_j)_\ell}
 =p^{-\ell}\frac{(qU_j/hU_i)_\infty}{(hU_j/U_i)_\infty}
     \frac{(h b_j/b_i)_\infty}{(q b_j/h b_i)_\infty}.
\]
The effective row argument after moving the \(p^{-\ell}\) factors
is \(v p^{-(r-i)}\). In Kaneko's notation take variables \(aC U_i\)
and starting point \((aC b_i)_{i=1}^r\), with
\[
 q^\gamma=h,\qquad q^\beta=1/C,\qquad
 q^\alpha=v p^{-(r-1)} .
\]
The one-body arguments in his weight are \(ca U_i,a U_i\), and
\(q^{\alpha+(i-1)(1-2\gamma)}=v p^{-(r-i)}\).
The generalized factorial arguments in his normalized formula
are \(q^{\alpha+r-1}h^{-(r-1)}=z\) and
\(q^{\alpha+\beta+r-1}=zh^{r-1}/C\). Homogeneity of \(P_\kappa\)
then gives \eqref{eq:two-block-moment}. To see the partition bounds
directly, use \(r\) integration variables \(T_i=aC U_i\) and \(d\)
auxiliary variables \(X_j\) in \cite[(5.1)]{KanekoSelberg}.
In the dual Cauchy expansion of \(\prod_{i,j}(1-T_iX_j)\), the
coefficient of \(P_{\kappa'}(\mathbf X;h,q)\) is
\((-1)^{|\kappa|}P_\kappa(\mathbf T;q,h)\) for every
\(\ell(\kappa)\le r,\ \kappa_1\le d\). This gives the rectangle
used here, including when the two block sizes differ.
The Schur-to-Macdonald
expansion has only partitions dominated by \(\lambda\), so the
first part remains at most \(d\).

The product and moment evaluations apply initially on a common
open range with \(0<q<1\) and \(1<t<1/q\). For example, take \(x=\delta^2\),
\(\zeta=\delta^{-1}\) and let \(\delta>0\) be sufficiently small
and generic. In both blocks \(q^\alpha=O(\delta)\) and
\(q^{\alpha+\beta}\) has order \(\delta^{-1}\). Thus
\(\Re\alpha\to+\infty\) and \(\Re(\alpha+\beta)\to-\infty\),
as required by the two sufficient inequalities in
\cite[condition \(\mathrm{(C2)}\)]{KanekoSelberg}. These strict
inequalities and the bounds for the Aomoto masses persist in
a neighborhood. On \eqref{eq:two-block-domain}
the geometric bounds are locally uniform away from poles.
The inequalities in the logarithms of the moduli define a
convex region by taking the individual bounds for each block.
The block identities are single-valued meromorphic identities
on the resulting connected complex domain, and extend there by
the identity theorem, with continuation in \(q,t\) from
positive real intervals. Thus summation against \(W_w\) agrees
with \(\Delta(\mathbf b)\mathcal A_w\mathcal M_w\) for all
insertions under consideration.

In descending order, the degrees \(d_i=\lambda_i+m-i\) of the
first minor give columns \(n+i-\lambda_i\). Its Laplace sign is
\((-1)^{mn-|\lambda|}\). The complementary degrees are
\(\mu_j+n-j\). Indeed, writing \(b=n+1-j\), the difference
between \(d_i\) and \(m+b-1-\lambda_b'\) is positive for
\(i\le\lambda_b'\) and negative for \(i>\lambda_b'\).
The Schur alternant formula now gives the factors in
\eqref{eq:two-block-finite}. Summing the two blocks cancels their
initial Vandermondes against those in \(\Delta(\bu)\).

For nonvanishing evaluate the rational
\(\mathcal R_{m,n}(\zeta)\) at \(\zeta=0\). By
\eqref{eq:two-block-moment} the functional there is evaluation at
\((D w^{-1},\ldots,D w^{-r})\), where \(D=q/ax\).
Reassembling the minors at these nodes gives a determinant
divided by the two within-block Vandermondes. Extracting \(D^k\)
from the column of degree \(k\) gives the entries
\(w^{-jk}-w\,w^{-(j-1)k}\) in row \(j\) of the block.
Adding \(w\) times each transformed row to the following row
within the same block produces \(w^{-jk}-w^j\).
These entries equal \(1-w^j\) times a monic polynomial of degree
\(k\) in \(w^{-j}\), common to all rows. Vandermonde evaluation
gives
\[
 \mathcal R_{m,n}(0)=
 D^{mn}\prod_{i=1}^m(1-t^i)\prod_{j=1}^n(1-s^j)
        \prod_{i=1}^m\prod_{j=1}^n(t^{-i}-s^{-j}),
\]
which is generically nonzero.
\end{proof}

The annulus is nonempty if \(|x|B_*L^N<1\). Since \(L>1\), the
unmarked argument \(\zeta=1\) generically fails the term test.

\medskip
\noindent\textit{Relation to Ramanujan's summation.}
For a single row with parameter \(w\) and starting node \(b\), the
marked sum is \((1-w)\Psi_w(\zeta x;b)\), where
\[
 \Psi_w(z;b)=\sum_{k\in\Z}\frac{(a b)_k}{(xa w b)_k}z^k
\]
is Ramanujan's \({}_1\psi_1\). With \(U=bq^k\), insertion of \(U^j\)
shifts \(z\) to \(q^jz\) and contributes \(b^j\). Evaluating the
two scalar sums by \eqref{eq:ramanujan} gives
\[
 b^j\frac{\Psi_w(q^jz;b)}{\Psi_w(z;b)}
  =(aC)^{-j}\frac{(z)_j}{(z/C)_j},
 \qquad j\ge0,\quad C=xw/q,
\]
when both sums converge. This is \eqref{eq:two-block-moment} for
the one-variable Macdonald polynomial \(P_{(j)}(U)=U^j\).

For \(m=n=1\), put \(F(z)=\Psi_t(z;u_1)\), \(G(z)=\Psi_s(z;u_2)\),
\(y_1=\zeta xs\) and \(y_2=\zeta xt\). The two terms in
\eqref{eq:two-block-finite} give
\[
 \mathcal S_{1,1}(\zeta)=\frac{(1-t)(1-s)}{u_1-u_2}
 \begin{vmatrix}
 (1+t)u_1 F(qy_1) & F(y_1)\\
 (1+s)u_2 G(qy_2) & G(y_2)
 \end{vmatrix}.
\]
Thus in this case the two minors use the mass and first moment
of each scalar Ramanujan sum.

\medskip
\noindent\textit{Two blocks of size two.}
For \(d>e\) define
\[
 B_w(d,e)=(1-w^{d+1})(1-w^{e+1})\,
            \mathcal M_w(e_2^e h_{d-e-1}),
 \qquad h_0=1,
\]
where \(h_j\) denotes the complete homogeneous symmetric function
in two variables. Then \eqref{eq:two-block-finite} reads
\begin{align*}
 \mathcal R_{2,2}
   ={}&B_t(3,2)B_s(1,0)-B_t(3,1)B_s(2,0)+B_t(3,0)B_s(2,1)\\
     &+B_t(2,1)B_s(3,0)-B_t(2,0)B_s(3,1)+B_t(1,0)B_s(3,2).
\end{align*}

The six insertions are \(1,e_1,e_2,h_2,e_1e_2,e_2^2\). Their
moments follow from \eqref{eq:two-block-moment} using
\(P_{(1)}=e_1\), \(P_{(1,1)}=e_2\), and
\[
 h_2=P_{(2)}-\frac{q-h}{1-qh}P_{(1,1)}.
\]
In two variables, multiplication by \(e_2\) adds \(1\) to each part of
the Macdonald index, so \(e_1e_2=P_{(2,1)}\) and \(e_2^2=P_{(2,2)}\).

\subsection{Independent determinantal row parameters}

Remove the two-block restriction in \eqref{eq:two-block-sum} and
use \(m\) freely varying determinantal row parameters. The resulting
sum is
\begin{equation}
 \sum_{\bk\in\Z^m}\mathcal K(\bk;\bu,\bt)
   (\zeta x)^{|\bk|}\prod_{i=1}^m
   \frac{(au_i)_{k_i}}{(axt_i u_i)_{k_i}} .
 \label{eq:independent-aomoto}
\end{equation}
For generic parameters with \(0<|t_i|<1\) for all \(i\), this sum
converges absolutely if
\[
  \max_i |t_i|<|\zeta|<1/|x|.
\]
Indeed, the row factors decay geometrically with ratios \(|\zeta x|\)
for positive indices and \(|t_i/\zeta|\) for negative indices.
The bound by \(P(\bk)\) from Section~\ref{sec:bilateral} gives a
uniform bound on the kernel in this range.

At \(\zeta=1\), we recover the sum of Theorem~\ref{thm:first}
under its hypotheses. For \(t_i=t\), we obtain \(D_m(t)\) times the full
Aomoto sum \eqref{eq:aomoto-product} with arguments \(X=\zeta x\) and
\(Y=t/\zeta\) in the domain \eqref{eq:aomoto-domain}, so that \(aXY=axt\).
Theorem~\ref{thm:two-block} gives an evaluation under the two-block
condition.

\begin{openproblem}
Is there an extension of Rains's skew \(q\)-Pfaff--Saalsch\"utz
summation with a Macdonald-type determinant and independent row
parameters \(t_1,\ldots,t_m\)? Can Cauchy's method applied to such a
finite identity give a product evaluation of \eqref{eq:independent-aomoto}
for independent \(t_1,\ldots,t_m\) and \(\zeta\)?
\end{openproblem}

One obstruction concerns the direct extension of the commuting
operators from Section~\ref{sec:aomoto-full}.
In \eqref{eq:aomoto-kernel}, replace \(t\) by \(t_i\) throughout row \(i\), including
in \(d_i\) and in the product over \(j\). This gives the kernel
\(\mathcal H\) of \eqref{eq:H} with independent row parameters. Denote the degree-\(d\) operator
by \(\mathsf{H}_d\). For
\[
 q=\tfrac12,\qquad (t_1,t_2)=(\tfrac13,\tfrac15),\qquad
 (v_1,v_2)=(1,-1),
\]
the coefficients of the shift \(\shift^{(2,1)}\) are
\begin{align*}
 [\shift^{(2,1)}]\mathsf{H}_1\mathsf{H}_2
 &=\frac{16}{15}\cdot\frac{88}{135}+\frac45\cdot\frac{784}{675}
 =\frac{16448}{10125},\\
 [\shift^{(2,1)}]\mathsf{H}_2\mathsf{H}_1
 &=\frac{32}{25}\cdot\frac45+\frac{56}{135}\cdot\frac{104}{75}
 =\frac{16192}{10125}.
\end{align*}
The two terms on the first line use initial shifts \((0,1),(1,0)\),
and those on the second use \((1,1),(2,0)\).
Their difference is \(256/10125\). Thus the homogeneous shift
operators of this particular independent-row kernel do not commute.

\section{Multivariate extensions of Jacobi's triple product identity}\label{sec:triples}

The two types of factorial dependence in
\eqref{eq:first} and \eqref{eq:liftpsi} yield distinct limits.
In the first sum each index receives a Gaussian. In the second
sum the Gaussian depends only on the total degree.

\begin{corollary}[A multivariate extension of Jacobi's triple product identity with individual arguments]\label{cor:coordinate}
Let \(w\ne0\), \(A_i=w u_i\), and \(0<|t_i|<1\) for all \(i\).
Then
\begin{equation}
 \sum_{\bk\in\Z^m}\mathcal K(\bk;\bu,\bt)
       \prod_{i=1}^m
         \frac{(-A_i)^{k_i}q^{\binom{k_i}{2}}}{(t_i A_i)_{k_i}}
   =\frac{1}{\Omega}\prod_{i=1}^m\frac{\theta(A_i)}{(t_i A_i)_\infty}.
 \label{eq:coordinate}
\end{equation}
\end{corollary}

\begin{proof}
Put \(a=w/x\) in \eqref{eq:first} and let \(x\to0\).
For fixed \(k_i\) the upper weight \(x^{k_i}(A_i/x)_{k_i}\)
tends to \((-A_i)^{k_i}q^{\binom{k_i}{2}}\).
For \(k_i\ge0\), this weight is a product of the factors
\(x-A_iq^j\), with all but a fixed number bounded by a constant
less than one on a sufficiently small disk about \(x=0\).
The lower factorial \((t_i A_i)_{k_i}\) is bounded away
from zero. For \(k_i=-h<0\), the full row factor is
\[
 t_i^h\,\frac{(q/t_i A_i)_h}{(qx/A_i)_h}.
\]
These estimates give a summable majorant by the bound on
\(\mathcal K\) in Section~\ref{sec:bilateral}, and the product
limit follows directly from \eqref{eq:first}.
\end{proof}

\begin{corollary}[A multivariate extension of Jacobi's triple product identity with a total-degree argument]\label{cor:totaltheta}
Let \(w\ne0\) and \(0<|t_i|<1\) for all \(i\). Then
\begin{equation}
 \sum_{\bk\in\Z^m}\mathcal K(\bk;\bu,\bt)
       (-w)^{|\bk|}q^{\binom{|\bk|}{2}}
      =\frac{(T)_\infty}{\Omega}\,\theta(w).
 \label{eq:totaltheta}
\end{equation}
\end{corollary}

\begin{proof}
In \eqref{eq:liftpsi} first set \(b=0\). For fixed \(a,z\)
the negative weight at \(S=-h\) can be written as
\[
 \frac{(a)_{-h}}{(b)_{-h}}z^{-h}
    =\frac{1}{(q/a)_h}\prod_{\ell=1}^h\frac{b-q^\ell}{az}.
\]
It is bounded geometrically on a sufficiently small disk in
\(b\), and the positive tail has a uniform bound proportional
to \(|z|^S\). Now let \(z\to0\) with \(az=w\) fixed.
For \(S\ge0\) the numerator weight
\(z^S(w/z)_S\) has a uniform geometric bound as in the preceding
proof. For \(S=-h<0\) it is
\((-1/w)^h q^{\binom{h+1}{2}}/(qz/w)_h\), a uniformly
summable Gaussian. Equation \eqref{eq:uniformslice} then
justifies the limit. Equivalently, insert
\(f(N)=(-w)^Nq^{\binom N2}\) in \eqref{eq:lift} and apply the
ordinary triple product.
\end{proof}

For \(m=1\), \eqref{eq:totaltheta} reduces to Jacobi's
triple product identity after division by \(1-t_1\).
In \eqref{eq:coordinate} the classical formula is recovered
when \(m=1\) and \(t_1\to0\).

\subsection{The limit of vanishing determinantal row parameters}

We now let \(t_i\to0\) for all \(i\). For fixed \(\bk\),
\eqref{eq:kernel} tends to
\begin{equation}
 \mathcal K_0(\bk;\bu)=
 \frac{\Delta(\bu q^{\bk})}{\Delta(\bu)}
 \prod_{i<j}q^{-k_j}
     (-u_i/u_j)^{k_i-k_j}q^{\binom{k_i-k_j}{2}} .
 \label{eq:kernelzero}
\end{equation}
This limit is also valid under the sums in
\eqref{eq:slice}, \eqref{eq:coordinate}, and \eqref{eq:totaltheta}.
For a nonnegative difference \(d_{ij}\), use the product
\[
 t_j^{d_{ij}}\,(u_i/t_j u_j)_{d_{ij}}
   =\prod_{\ell=0}^{d_{ij}-1}(t_j-(u_i/u_j)q^\ell).
\]
For a negative difference use the corresponding product with
\(t_i\) in \eqref{eq:pairreverse}. On a fixed small polydisk in
\(\bt\) these give a uniform bound
\(C\rho^{\sum_{i<j}|k_i-k_j|}\), for some \(0<\rho<1\), after the
\(q\)-powers are combined with the determinant estimate.
This proves domination on each fixed-total slice, uniformly
up to common translations. In \eqref{eq:coordinate} the
negative row after reversal is
\(t_i^h(q/t_i A_i)_h=\prod_{\ell=1}^h(t_i-q^\ell/A_i)\),
again uniformly geometrically bounded. The positive row
retains a Gaussian. These bounds justify the coordinate limit
as well.

At every fixed total \(N\), collecting the powers in
\eqref{eq:kernelzero} gives
\[
 \mathcal K_0(\bk;\bu)=
 \frac{\Delta(\bu q^{\bk})}{\Delta(\bu)}
 (-1)^{(m-1)N}q^{m\sum_i\binom{k_i}{2}-\binom N2}
 \prod_i u_i^{m k_i-N}.
\]
The product in \eqref{eq:slice} becomes
\((q)_\infty^{-1}\prod_{i,j}(qu_i/u_j)_\infty\).
These are precisely the summand
and evaluation of \cite[Proposition~4.2]{MilneSchlosser} at
\(x_i=u_i\) and \(b_1=\cdots=b_m=0\).
At \(N=0\), \eqref{eq:slice} therefore gives
\begin{equation}
 \sum_{\substack{\bk\in\Z^m\\|\bk|=0}}
 \frac{\Delta(\bu q^{\bk})}{\Delta(\bu)}
       \prod_{i=1}^m u_i^{m k_i}q^{m k_i^2/2}
    =(q)_\infty^{m-1}\prod_{i<j}(qu_i/u_j,qu_j/u_i)_\infty.
 \label{eq:macdonald}
\end{equation}
Indeed,
\(\sum_{i<j}(k_i-k_j)^2=m\sum_i k_i^2-|\bk|^2\),
and at fixed total zero the sign and linear \(q\)-powers in
\eqref{eq:kernelzero} cancel. Multiplication by
\(\prod_{i<j}(1-u_i/u_j)\) puts the right side in theta
form. Equation \eqref{eq:macdonald} is the
\(A_{m-1}^{(1)}\) Macdonald denominator identity for \(m\ge2\)
\cite{Macdonald,RosengrenSchlosser}. Thus \eqref{eq:slice}
also gives a deformation of this identity with \(m\) row
parameters.

We take the same zero-parameter limit in \eqref{eq:coordinate}.
Multiplying the result by \(\prod_{i<j}(1-A_i/A_j)\), and
writing \(d_{ij}=k_i-k_j\), gives
\begin{align}
 &\sum_{\bk\in\Z^m}\prod_{i=1}^m(-A_i)^{k_i}q^{\binom{k_i}{2}}
    \prod_{i<j}(1-(A_i/A_j)q^{d_{ij}})
            (-A_i/A_j)^{d_{ij}}q^{\binom{d_{ij}}{2}}
 \notag\\
 &\qquad\qquad
   =(q)_\infty^m\prod_{i=1}^m\theta(A_i)
                  \prod_{i<j}\theta(A_i/A_j).
 \label{eq:extraaffine}
\end{align}
The right-hand side is the \(A_m^{(1)}\) denominator product at
\(A_1,\ldots,A_m,1\). In \eqref{eq:extraaffine}, the total \(|\bk|\)
is unrestricted. We now relate this series to the root-lattice expansion.

Put \(r=m+1\), \(A_r=1\), \(k_r=0\) and \(S=|\bk|\).
Expand the Vandermonde factors on the left of
\eqref{eq:extraaffine} with increasing column exponents.
A term chooses a permutation \((s_1,\ldots,s_m)\) of
\(0,\ldots,m-1\). Set \(s_r=m\). The powers of \(A_i\)
are \(r k_i+s_i-S-(i-1)\) for \(i\le m\). The power of
\(q\) and the sign are respectively
\begin{equation}
 \sum_{i=1}^{r}\left(r\binom{k_i}{2}+s_i k_i\right)-\binom S2,
 \qquad (-1)^{mS}\sgn(s_1,\ldots,s_r).
 \label{eq:unconstrainedexponents}
\end{equation}
To put the indices in the form used in the \(A_m^{(1)}\) denominator
sum, set \(n_i=rk_i+s_i-S\) and divide each \(n_i\) by \(r\).
\[
 n_i=r\ell_i+p_i,\qquad 0\le p_i<r.
\]
The remainders satisfy \(p_i\equiv s_i-S\pmod r\). Subtracting \(S\)
permutes the residue classes modulo \(r\), so \((p_1,\ldots,p_r)\)
is a permutation of \(0,\ldots,r-1\). Also, since \(\sum_i k_i=S\),
\[
 r\sum_i\ell_i=\sum_i n_i-\sum_i p_i
 =\sum_i s_i-\sum_i p_i=0.
\]
Thus the quotients form the required zero-sum tuple.

Conversely, given a zero-sum integer tuple \(\boldsymbol\ell\) and
a permutation \(\mathbf p\), form \(n_i=r\ell_i+p_i\). Since \(k_r=0\)
and \(s_r=r-1\), recover \(S=r-1-n_r\). Take \(s_i\) to be the
remainder of \(p_i+S\) modulo \(r\) and set \(k_i=(n_i+S-s_i)/r\).
Then \(s_r=r-1\), \(k_r=0\), and \(\sum_i k_i=S\). This gives
the inverse reindexing.

The permutation \(\mathbf p\) is obtained from \(\mathbf s\) by
subtracting \(S\) modulo \(r\) from every entry. A shift by one is
an \(r\)-cycle and has sign \((-1)^{r-1}\). Hence
\(\sgn(\mathbf p)=(-1)^{(r-1)S}\sgn(\mathbf s)\), which gives
the sign in \eqref{eq:unconstrainedexponents}. The exponents of
\(A_i\) agree since \(r\ell_i+p_i=rk_i+s_i-S\).

For the power of \(q\), use \(\sum_i\ell_i=0\) to write the exponent
in the denominator sum as
\[
 \sum_i\left(r\binom{\ell_i}{2}+p_i\ell_i\right)
 =\frac{\sum_i n_i^2-\sum_i p_i^2}{2r}.
\]
Since \(n_i=rk_i+s_i-S\) and \(\sum_i p_i^2=\sum_i s_i^2\),
expanding the squares and using \(\sum_i k_i=S\) and
\(\sum_i s_i=r(r-1)/2\) gives
\[
 \frac{\sum_i n_i^2-\sum_i p_i^2}{2r}
 =\sum_i\left(\frac r2 k_i^2+s_i k_i\right)-\frac{S^2+(r-1)S}{2}
 =\sum_i\left(r\binom{k_i}{2}+s_i k_i\right)-\binom S2.
\]
This is the exponent in \eqref{eq:unconstrainedexponents}.
Therefore the terms agree
with \eqref{eq:macdonald} in \(r\) variables after multiplying
it by its Vandermonde factor \(\prod_{i<j}(1-A_i/A_j)\) and
expanding the determinant. The determinant summation
\eqref{eq:coordinate} thus deforms an unrestricted
representation of the \(A_m^{(1)}\) denominator identity.

Set \(q=p^{2m+1}\) and principally specialize the finite alphabet
\((A_1,\ldots,A_m,1)\) to \((p^m,\ldots,p,1)\), where \(0<|p|<1\).
The argument \(p^j\) occurs
once among the \(A_i\) and \(m-j\) times among the ratios \(A_i/A_k\)
with \(i<k\). Thus the factor
\(\theta(p^j;q)=(p^j,p^{2m+1-j};p^{2m+1})_\infty\)
occurs with multiplicity \(m+1-j\). Splitting \((p;p)_\infty\)
into residue classes modulo \(2m+1\) gives
\[
 (p;p)_\infty=(q;q)_\infty
 \prod_{j=1}^m(p^j,p^{2m+1-j};p^{2m+1})_\infty.
\]
Dividing the specialized product by \((p;p)_\infty^m\) therefore leaves
\begin{equation}
 \prod_{j=1}^m
   (p^j,p^{2m+1-j};p^{2m+1})_\infty^{\,1-j}.
 \label{eq:principal}
\end{equation}
For \(m=2\), the pair of residue classes \(1,4\bmod 5\) has exponent
\(0\) and the pair \(2,3\bmod 5\) has exponent \(-1\). The resulting
product \(1/(p^2,p^3;p^5)_\infty\) is the product side of the second
Rogers--Ramanujan identity.

\section{Multivariate \texorpdfstring{\({}_2H_2\)}{2H2} summations of types \texorpdfstring{\(C\) and \(D\)}{C and D}}\label{sec:dougall}

Gustafson \cite[Theorem~1.11]{Gustafson} obtained a multilateral extension
of Dougall's \({}_2H_2\) summation associated with \(U(n)\), and Baker and
Forrester \cite[Section~6.3, Eqs.~(6.14)--(6.15)]{BakerForrester} obtained
a Jack-polynomial extension summed over weakly decreasing integer tuples.
The same evaluation also occurs as the normalization of Olshanski's
\(zw\)-measures \cite[Theorem~2.2, Eq.~(2.9)]{Olshanski}.
We first give a determinant proof of Gustafson's evaluation in
Remark~\ref{rem:gustafson2h2}. We then use the same reduction to
one-variable bilateral sums, evaluating the even and odd moments by
means of Dougall's summation, to obtain the type \(C\) and \(D\) evaluations
in Theorem~\ref{thm:dougall-weyl}.

\begin{remark}[Gustafson's \({}_2H_2\) summation]\label{rem:gustafson2h2}
Here \((u)_k=\Gamma(u+k)/\Gamma(u)\) is the ordinary rising factorial.
Assume \(s=\sum_{\ell=1}^{m+1}(b_\ell-a_\ell)\) satisfies \(\Re s>m\), and put
\begin{gather*}
 S(\mathbf x)=\sum_{\bk\in\Z^m}
 \frac{\Delta(\mathbf x+\bk)}{\Delta(\mathbf x)}
 \prod_{i=1}^{m}\prod_{\ell=1}^{m+1}
       \frac{(a_\ell+x_i)_{k_i}}{(b_\ell+x_i)_{k_i}},\\
 h(z)=\prod_{\ell=1}^{m+1}
 \frac{1}{\Gamma(1-a_\ell-z)\Gamma(b_\ell+z)}.
\end{gather*}
Gustafson's evaluation \cite[Theorem~1.11]{Gustafson} can be written as
\begin{equation}
 \Delta(\mathbf x)S(\mathbf x)\prod_{i=1}^{m}h(x_i)
 =\frac{\Gamma(s-m)}{\prod_{i,j=1}^{m+1}\Gamma(b_j-a_i)}
   \prod_{1\le i<j\le m}\frac{\sin\pi(x_i-x_j)}{\pi}.
 \label{eq:gustafson2h2}
\end{equation}
Vandermonde expansion and reflection give
\begin{gather*}
 \Delta(\mathbf x)S(\mathbf x)\prod_{i=1}^m h(x_i)
  =\det_{1\le i,j\le m}[F_{m-j}(x_i)],\\
 F_d(z)=\sum_{k\in\Z}(-1)^{(m+1)k}(z+k)^d h(z+k),
 \qquad 0\le d<m .
\end{gather*}
Both tails converge locally uniformly since \(h(z+k)=O(|k|^{-\Re s})\)
on compact sets. The finite Fourier expansion below is a special case of
Bradley-Thrush \cite[Lemma~3-28, Eq.~(3-30), pp.~93--94]{BradleyThesis}.
We give a direct proof.
On \(0\le\Re z\le1\), reflection in the first gamma factor of
each pair for \(k\ge0\), and in the second for \(k<0\), gives by
Stirling's formula
\[
 |F_d(z)|=O\bigl(e^{(m+1)\pi|\Im z|}
             (1+|\Im z|)^{d+1-\Re s}\bigr).
\]
The gamma quotients contribute
\(O((1+|k|+|\Im z|)^{-\Re s})\) for large \(|\Im z|\).
The shift \(F_d(z+1)=(-1)^{m+1}F_d(z)\) allows frequencies in
\((m+1)/2+\Z\). Moving the Fourier coefficient integral vertically
excludes \(|\nu|\ge(m+1)/2\), including equality since
\(d+1-\Re s<0\). This leaves \(\nu_j=(m+1)/2-j\), \(1\le j\le m\). Hence the moment determinant
is a constant independent of \(\mathbf x\) times
\(\det[e^{2\pi\mathrm{i}\nu_jx_i}]\), which by Vandermonde's formula
equals \((2\mathrm{i})^{\binom m2}\prod_{i<j}\sin\pi(x_i-x_j)\).

At \(x_i=1-b_i\), the factor \(1/\Gamma(1+k_i)\) in the normalized
summand removes all terms with \(k_i<0\). Milne's \(U(m)\) Gauss
summation, in the form given by Manashov \cite[(2.3)--(2.4)]{Manashov},
gives
\[
 S(1-b_1,\ldots,1-b_m)=
 \frac{\Gamma(s-m)\prod_{i=1}^{m}\Gamma(1+b_{m+1}-b_i)}
      {\prod_{\ell=1}^{m+1}\Gamma(b_{m+1}-a_\ell)}.
\]
Substituting these nodes and using
\(\Gamma(1+z)\Gamma(1-z)=\pi z/\sin\pi z\) gives the coefficient in
\eqref{eq:gustafson2h2}.
\end{remark}

In the derivation of Gustafson's summation \eqref{eq:gustafson2h2},
we wrote the multilateral sum as a determinant whose entries are
one-variable bilateral sums. The same reduction follows from
multilinearity in the rows, as used in \cite{SchlosserDet}. If the
one-variable sums on the right converge absolutely, then
\begin{equation}
 \sum_{\bk\in\Z^r}
    \det_{1\le i,j\le r}\bigl[f_{ij}(k_i)\bigr]\prod_{i=1}^r W_i(k_i)
 =\det_{1\le i,j\le r}
     \left[\sum_{k\in\Z} W_i(k)f_{ij}(k)\right].
 \label{eq:scalar-row-moments}
\end{equation}
Expansion of the determinant makes this an identity between finite
sums of products of scalar series. In Section~\ref{sec:two-block},
the expansion into complementary minors gives the corresponding
reduction with coupled indices in each block. For the ordinary
weights below, we choose polynomial columns that shift the
parameters of Dougall's bilateral sum.

\begin{samepage}
Write \(\Gamma(u_1,\ldots,u_\ell)\) for a product of gamma functions.
For \(r\ge1\), let
\begin{gather*}
 A_i=a+x_i,\qquad C_i=c+x_i,\qquad
 \sigma=c+d-a-b,\qquad
 W_i(k)=\frac{(A_i,b)_k}{(C_i,d)_k},\\
 Y_i=x_i+\frac{a+c-1}{2},\qquad
 Z_i=x_i+\frac{a+c-b-d}{2},\qquad
 y_i=Y_i+k_i .
\end{gather*}
\end{samepage}
We write \(\mathbf y^2=(y_1^2,\ldots,y_r^2)\), and similarly for
\(\mathbf Y^2\) and \(\mathbf Z^2\). For \(\Re\sigma>1\), Dougall's
\({}_2H_2\) summation \cite[Eq.~16.4.17]{DLMF} gives
\begin{equation}
 G_i:=\sum_{k\in\Z} W_i(k)
 =\frac{\Gamma(1-A_i,1-b,C_i,d,\sigma-1)}
        {\Gamma(C_i-A_i,C_i-b,d-A_i,d-b)} .
 \label{eq:dougall-mass}
\end{equation}

\begin{theorem}[Multivariate extensions of Dougall's \({}_2H_2\) summation of types \(C\) and \(D\)]\label{thm:dougall-weyl}
Let \(\varepsilon=0\) or \(1\), and assume
\(\Re\sigma>2r-1+\varepsilon\) with generic parameters. Then
\begin{equation}
 \sum_{\bk\in\Z^r}\Delta(\mathbf y^2)
      \prod_{i=1}^r y_i^\varepsilon W_i(k_i)
 =
 \Delta(\mathbf Z^2)\prod_{i=1}^r
       \bigl(Z_i^\varepsilon G_i\bigr)
 \prod_{j=0}^{r-1}
       \frac{(1+a-c)_{2j+\varepsilon}}{(2-\sigma)_{2j+\varepsilon}}.
 \label{eq:dougall-weyl}
\end{equation}
The convergence bound is generically sharp.
\end{theorem}

The factors \(\Delta(\mathbf y^2)\) and
\(\Delta(\mathbf y^2)\prod_i y_i\) are the Weyl polynomials of types
\(D_r\) and \(C_r\), respectively. Thus \eqref{eq:dougall-weyl} gives
both evaluations by the same calculation. For \(r=1\), the cases
\(\varepsilon=0\) and \(\varepsilon=1\) give Dougall's summation
\eqref{eq:dougall-mass} and its first moment with the factor
\(Y_1+k\), respectively. The normalized
version is obtained by dividing by
\(\Delta(\mathbf Y^2)\prod_i Y_i^\varepsilon\), with pair product
\[
 \frac{\Delta(\mathbf Z^2)}{\Delta(\mathbf Y^2)}
  =\prod_{i<j}
    \frac{x_i+x_j+a+c-b-d}{x_i+x_j+a+c-1}.
\]

\begin{proof}
Put \(\lambda=(1+a-c)/2\) and \(\mu=(2-\sigma)/2\). The polynomial
\[
 P_j(y)=(\lambda+y,\lambda-y)_j
\]
has degree \(j\) in \(y^2\) and leading coefficient \((-1)^j\).
Consequently the determinant with ascending columns
\(P_0(y_i),\ldots,P_{r-1}(y_i)\) is \(\Delta(\mathbf y^2)\).
Multiplication of row \(i\) by \(y_i^\varepsilon\) inserts the
remaining Weyl factor.

In either tail, \(|W_i(k)|\) is asymptotic to a nonzero constant
times \(|k|^{-\Re\sigma}\) for generic parameters. This follows from
gamma quotients, using \((u)_{-k}=(-1)^k/(1-u)_k\) for negative
indices. The degree in each \(y_i\) is at most \(2(r-1)+\varepsilon\).
This gives absolute convergence under the stated bound and justifies
\eqref{eq:scalar-row-moments}. Fixing all but one index attains this
highest degree for generic parameters, which gives necessity for
absolute convergence.

Writing \(y_i=Y_i+k\) in the scalar row sums, we have
\[
 W_i(k)P_j(y_i)
  =(A_i,1-C_i)_j\,\widehat W_{i,j}(k),\qquad
 \widehat W_{i,j}(k)=\frac{(A_i+j,b)_k}{(C_i-j,d)_k}.
\]
Applying \eqref{eq:dougall-mass} with these shifts, and dividing
gamma factors, gives the even moment
\begin{equation}
 \sum_{k\in\Z} W_i(k)P_j(y_i)
 = G_i\frac{(1+a-c)_{2j}}{(2-\sigma)_{2j}}\,
           (\mu+Z_i,\mu-Z_i)_j.
 \label{eq:dougall-even-moment}
\end{equation}
Here the last two factors are \((1+A_i-d,1+b-C_i)_j\).

For the odd moments set
\(F(k)=(k+C_i-j-1)(k+d-1)\widehat W_{i,j}(k)\). The recurrence of
the shifted weight gives
\[
 F(k+1)-F(k)
 =\bigl[(2-\sigma+2j)y_i-(1+a-c+2j)Z_i\bigr]
      \widehat W_{i,j}(k).
\]
Since \(\Re(\sigma-2j)>2\) for \(0\le j<r\) when
\(\varepsilon=1\), the two tails of \(F\) tend to zero.
Summation shows that the odd moment is the even moment
\eqref{eq:dougall-even-moment} times
\(Z_i(1+a-c+2j)/(2-\sigma+2j)\).

In the evaluated determinant, factor \(Z_i^\varepsilon G_i\)
from row \(i\) and
\((1+a-c)_{2j+\varepsilon}/(2-\sigma)_{2j+\varepsilon}\)
from the column indexed by \(j\). The remaining columns have
entries \((\mu+Z_i,\mu-Z_i)_j\), with the same leading terms in
\(Z_i^2\) as before. Their determinant is \(\Delta(\mathbf Z^2)\),
which gives \eqref{eq:dougall-weyl}.
\end{proof}

\section*{Funding}
The author gratefully acknowledges earlier support from the Austrian
Science Fund (FWF), grant DOI \url{https://doi.org/10.55776/P32305}.

\section*{Declaration of competing interests}
The author declares no competing interests.

\section*{Author contribution}
Michael J. Schlosser is the sole author and takes responsibility for
the mathematical results and the manuscript.

\section*{Data availability}
The results are theoretical and do not rely on any research dataset.

\section*{Declaration of generative AI and AI-assisted technologies in the manuscript preparation process}
The author used OpenAI's ChatGPT to assist with drafting and editing the
manuscript, exploring derivations, and checking formulas symbolically and
numerically. The author reviewed and edited the content and takes full
responsibility for the published article.

\end{document}